\documentclass[a4paper,11pt]{article}
\usepackage[margin=3cm]{geometry} 

\usepackage[english]{babel} 
\usepackage[utf8]{inputenc} 
\usepackage[T1]{fontenc}   

\usepackage{authblk} 

\usepackage{amsmath}
\usepackage{mathtools}
\usepackage{amsthm}
\usepackage{amssymb} 
\usepackage{stmaryrd} 
\usepackage{dsfont} %

\usepackage{xcolor} 

\usepackage{enumitem} 
\usepackage{algorithm, algorithmic} 
\usepackage[all]{xy} 
\usepackage{url} 

\usepackage{graphicx} 
\usepackage{epstopdf} 
\usepackage{tikz} 
\usetikzlibrary{calc,arrows}
\usepackage{caption} 
\usepackage{float} 

\usepackage{hyperref} 
\usepackage{cleveref} 

\newcommand{\bfI}{\mathbf{I}}
\newcommand{\bfPsi}{\mathbf{\Psi}}

\newcommand{\bfG}{\mathbf{G}}

\newcommand{\bfb}{\mathbf{b}}
\newcommand{\bfX}{\mathbf{X}}
\newcommand{\bfx}{\mathbf{x}}

\newcommand{\bfK}{\mathbf{K}}

\DeclareMathOperator\Var{\mathbb{V}ar}

\DeclareMathOperator\Id{Id}

\DeclareMathOperator\bigo{\mathcal O}
\DeclareMathOperator\Law{Law}

\renewcommand{\le}{\leqslant}
\renewcommand{\leq}{\leqslant}

\renewcommand{\geq}{\geqslant}

\newcommand{\ph}{\varphi}

\newcommand{\dd}{\mathrm{d}}

\DeclareMathOperator\one{\mathds{1}}

\newcommand{\mrm}[1]{\mathrm{#1}}

\newcommand{\bbE}{\mathbb{E}}

\newcommand{\bbL}{\mathbb{L}}

\newcommand{\bbN}{\mathbb{N}}

\newcommand{\bbP}{\mathbb{P}} 

\newcommand{\bbR}{\mathbb{R}}

\newcommand{\calA}{\mathcal{A}}
\newcommand{\calB}{\mathcal{B}}

\newcommand{\calF}{\mathcal{F}}

\newcommand{\calI}{\mathcal{I}}

\newcommand{\calP}{\mathcal{P}}
\newcommand{\calQ}{\mathcal{Q}}

\newcommand{\calS}{\mathcal{S}}

\newcommand{\pa}[1]{\left(#1\right)}
\newcommand{\br}[1]{\left [#1\right ]}

\newcommand{\set}[1]{\left\{#1\right\}}
\newcommand{\abs}[1]{\left \lvert #1 \right \rvert}
\newcommand{\norm}[1]{\left\Vert#1\right\Vert}

\newcommand{\qpair}{\calQ^{\mrm{pair},\mathbf{b}}}

\numberwithin{equation}{section}

\newtheorem{The}{Theorem}[section]
\newtheorem{Lem}[The]{Lemma}
\newtheorem{Pro}[The]{Proposition}

\newtheorem{Cor}[The]{Corollary}

\newtheorem{Def}[The]{Definition}

\newcommand{\newmarkedtheorem}[1]{%
  \newenvironment{#1}
    {\pushQED{\qed}\csname inner@#1\endcsname}
    {\popQED\csname endinner@#1\endcsname}%
  \newtheorem{inner@#1}%
}

\theoremstyle{definition}
\newmarkedtheorem{Exa}[The]{Example}
\newmarkedtheorem{Rem}[The]{Remark}

\title{Extended variance estimation in Sequential Monte Carlo}
\author[1]{Fr\'ed\'eric C\'erou}
\author[1]{Patrick H\'eas}
\author[1]{Mathias Rousset}
\affil[1]{IRMAR and INRIA, University of Rennes, France.}

\begin{document}
\maketitle
\begin{abstract}
    This paper proposes and analyses estimators of generic second-order Feynman-Kac averages from the output of a given run of a multinomial Sequential Monte Carlo (SMC) method. Second-order Feynman-Kac averages can be used in particular to express the asymptotic variance of classical SMC estimation of target expectations. Such estimators rely on coalescence patterns within the genealogical tree generated by the considered SMC simulation. Unbiasedness and standard convergence rates of \(\mathcal{O}(1/N)\) for the quadratic error are established using a martingale argument. This extends previous works as the second-order target is generic and need not match the specific weights and probability transitions of the SMC sample used to construct the proposed estimators. We apply these results to estimate the full asymptotic variance landscape and its derivatives when using a parametric family of SMC schemes. These estimators are subsequently used for variance optimization in a companion paper~\cite{companionPractice}.
\end{abstract}

{\noindent\textbf{Keywords:} Sequential Monte Carlo; Feynman-Kac formulae; interacting particle systems; genealogical trees; coalescence; asymptotic variance estimation; second-order Feynman-Kac averages; martingales; importance sampling.

}

\noindent\textbf{Declaration on the use of AI:} This project started about two years ago, and all mathematical content (results, proofs and numerical experiments) was developed by the authors without the help of AI tools. A generative AI assistant was used only on the final written version, to proofread the manuscript. This review led to extremely minor local corrections, and did not change the main results nor the setting. The authors take full responsibility for the final version.

\section{Introduction}
Sequential Monte Carlo (SMC), see~\cite{chopin2020introduction,delmoral04a,doucet01a,liu2001}, is a well-known and ubiquitous sample-based Monte Carlo method that enables the unbiased estimation of any target quantity that can be expressed in the form of a Feynman-Kac average $$\gamma_n(\ph_n) := \bbE \br{ \ph_n(\bfX_n) G_0(\bfX_0) \ldots G_{n-1}(\bfX_{n-1})},$$ in which $(G_p)_{p \geq 0}$ is a sequence of positive weights, and $(\bfX_n)_{n \geq 0}$ is a random process that can be simulated. The method is a sequential variance reduction approach based on selection by weights of individuals within the sample of size $N$, making the associated empirical distributions $\eta^N_p$ approximate the normalized measures $\eta_p := \gamma_p / \gamma_p(\one)$, along with an approximation $\gamma^N_p(1)$ of $\gamma_p(\one)$, for each time step $p \geq 0$. The weighted non-normalized counterpart $\gamma^N_p=\gamma_p^N(\one) \times \eta^N_p$ is used to estimate without bias the above target $\gamma_p$ (see next sections for a precise definition).

At each given time step in the SMC method, the sequential selection mechanism has generated a genealogical tree defined by tracking back in time the ancestors of each individual (or particle) in the sample. In the special case where the selection mechanism in SMC is of multinomial type, the pioneering works in~\cite{zbMATH05566100,zbMATH05956520} have analysed in great details the  variance and higher moments of the particle empirical (normalized or not) distribution using the combinatorial information contained in this genealogical tree. Of particular practical importance is the variance, say $\Var(\gamma^N_p(\phi))$, for any given test function $\phi$,  and \textit{a posteriori} estimators of the latter were indeed subsequently proposed and discussed first in~\cite{zbMATH06279915} (with $1/N$-bias) and in a more systematic fashion in \cite{zbMATH06991022}, with quadratic error (the 'variance of variance estimator') of order $\bigo(1/N)$, and no bias. Extensions to adaptive SMC have recently been studied in~\cite{du2021variance,du2020sequential}. By \emph{a posteriori} estimation (a term used traditionally in numerical analysis), we mean here a deterministic computation based solely on the data sampled by the (single) considered SMC run and the combinatorial structure of the associated genealogical tree, with no substantial additional cost (in particular no additional simulation or evaluation of the underlying model $(\bfX_p,G_p)_{p \geq 0}$). Similar estimators were proposed for the asymptotic variance $\lim_{N \to + \infty} N \Var(\gamma^N_p(\phi))$.
Efficient implementations and discussions about numerical aspects of variance estimators can be found in \cite{zbMATH06714324} using ideas from efficient smoothing in \cite{zbMATH07824089}, and in \cite{zbMATH07049414,zbMATH07715456} for the question of numerical stability, which is also related to the large particle behaviour of the coalescence tree as studied in \cite{zbMATH07711483,koskela2026genealogicalprocessessequentialmonte}. 
 
 A key insight in the aforementioned studies when dealing with second order moments is the fact that the latter can be expressed using \emph{second-order} Feynman-Kac averages defined by
 \begin{equation}\label{eq:second-order}
 \bbE \br{ \Phi_n(\bfX_n,\bfX'_n) G_0(\bfX_0)G_0(\bfX'_0) \ldots G_{n-1}(\bfX_{n-1})G_{n-1}(\bfX'_{n-1})} ,
 \end{equation}
 where in the above $(\bfX_n')_{n \geq 0}$ is an auxiliary process with independent and identical dynamical distribution as $(\bfX_n)_{n \geq 0}$ but forced to \emph{coalesce} with the latter at some prescribed times $p_1,p_2, \ldots$. Coalescence simply means here that one sets $\bfX'_{p_\alpha} = \bfX_{p_\alpha}$ at those coalescence times, the dynamics being free and independent elsewhere. The key idea is then that appropriate averaging in the SMC genealogical tree over sub-trees with the same structure enables to construct unbiased estimators of~\eqref{eq:second-order}.
 
 In the present work, we show, using a martingale approach, that those estimators can be extended to \textit{a posteriori} estimate \emph{any} second-order Feynman-Kac average of the form 
 $$ \bbE \br{ \Phi_n(\bfX_n,\bfX'_n) \widetilde G_0(\bfX_0)  \widetilde G_0(\bfX'_0) \ldots  \widetilde G_{n-1}(\bfX_{n-1})  \widetilde G_{n-1}(\bfX'_{n-1})}, $$ in which the modified weights $(\widetilde G_ p )_{p\geq 0}$ can be chosen freely \textit{a posteriori} and need not be related to the weights $(G_p)_{p \geq 0}$ used in the initial SMC simulation. Our main result, Theorem~\ref{theorem:martingale}, will prove the associated martingale property with $\bigo(1/N)$ quadratic variation, showing that those estimators are indeed unbiased with variance of order $\bigo(1/N)$.

 The martingale property of the variance estimators was not emphasized before in the literature, although it was mentioned as a technical result in \cite{du2021variance} (Lemma 4.1) and \cite{du2020sequential} (Proposition 3.7.9). 
 
 This result has interesting practical consequences since the practitioner is able to anticipate without overhead cost what would be the fluctuations of any SMC simulation performed with different weights (or a different absolutely continuous model distribution more generally). We call this approach the \textit{a posteriori} estimation of the (asymptotic) \emph{variance landscape}. For the estimation of the asymptotic variance the estimators are very similar to the known classical case. The non-asymptotic variance landscape can also be estimated but it has an intricate form that would require all the coalescence plans (see definition \ref{defcoalplan}), and is not given in the concise and  elegant form proposed in~\cite{zbMATH06991022} that simply tracks pairs without any common ancestor.  
 
 In a companion paper~\cite{companionPractice}, we study the application of this idea to an SMC dynamical importance sampling method, in which the weights are constructed from an importance function, the target averages being as usual independent of this importance function. The estimator of the asymptotic variance is then used to iteratively \emph{optimize the importance function} by direct minimization of the objective function defined by the asymptotic variance landscape. This approach improves the importance function  and may in some cases drastically reduce variance within few iterations of the SMC method.
 
 The paper is organized as follows. Section~\ref{sec:2ndorderanalysis} introduces second-order Feynman-Kac averages in relation to standard Sequential Monte Carlo (SMC) estimation results. In Section~\ref{sec:estim_main}, we exploit SMC genealogical lineages to define estimators for these averages and prove their consistency via a martingale argument. Specifically, we establish their unbiasedness and provide convergence rates for the quadratic error. Section~\ref{sec:appli} applies these results to estimate the SMC asymptotic variance landscape and derivatives, with application in the context of importance sampling within a parametric family of importance functions.

\section{Second-order analysis of SMC}\label{sec:2ndorderanalysis}

We consider $(\bfX_p)_{p \geq 0}$ a time dependent Markov chain taking values in standard Borel state spaces $\calS_p$ for $p \geq 0$, with probability transition from $\calS_{p-1}$ to $\calS_p$ denoted $M_{p}(\bfx_{p-1}, \dd \bfx_{p})$ and initial  distribution $\eta_0 = \Law(\bfX_0)$.

For each $p \geq 0 $, $G_p : \calS_{p} \to ]0,+\infty[$ will denote the measurable weight functions used in the original SMC method, while $\psi_p: \calS_{p} \to \bbR$ and $\psi'_p: \calS_{p} \to \bbR $ are two auxiliary functions independent of the SMC simulation that will be used for the generalized second-order estimators. 

\begin{Rem} As mentioned in the introduction, if one chooses $$\psi_p = \psi'_p = \frac{\widetilde G_p}{G_p}$$ where $\widetilde G_p : \calS_{p} \to ]0,+\infty[$ is a modified weight function, the second-order Feynman-Kac averages defined below will be related to the variance of a SMC simulation generated using the weights $(\widetilde G_p)_{p \geq 0}$.
\end{Rem}

Throughout this work, $n$ will denote a given time horizon at which the SMC simulations are stopped.

\subsection{Second order Feynman-Kac averages}\label{sec:secondFK}

Second-order Feynman-Kac averages depend on the specific coalescence plan used.
\begin{Def}[Coalescence plan] \label{defcoalplan} A coalescence plan is a binary sequence $ \bfb: \bbN \to \set{0,1}$, in which $\bfb(p) = 1$ indicates that a coalescence occurs at time $p$, while $\bfb(p)=0$ indicates a free evolution. We denote the partial sequence by
\[
\bfb_n = (\bfb(0), \ldots , \bfb(n)) \in \set{0,1}^{n+1},
\]
and the total number of ones in $\bfb_n$ is denoted 
\[
\abs{\bfb_n} := \sharp \set{p \in \llbracket 0, n \rrbracket: \, \bfb(p) = 1 }.
\]
The \emph{associated coalescence times} are defined by the strictly increasing sequence 
\[
(p_\alpha)_{\alpha \geq 1}, 
\]
that is $\bfb(p) = 1$ if and only if $p$ belongs to $\set{p_1,p_2,\ldots}$.
\end{Def}
To describe the second-order probability transition in second-order averages we need the following.
\begin{Def}[Coalescence transition] For each $p \geq 1$, the \emph{coalescence transition}, generically denoted with a slight abuse of notation $C$, is the (Dirac) probability kernel from $\calS_{p} \times \calS_{p}$ onto itself defined by the map \[C:(\bfx,\bfx') \mapsto \delta_{(\bfx,\bfx)} . \]
\end{Def}

\begin{Def}[Auxiliary trajectory]\label{def:second_traj}
Let a coalescence plan $\bfb : \bbN \to \set{0,1}$ and a Markov chain $(\bfX_p)_{p \geq 0}$ with probability transition $(M_p)_{p \geq 1}$ be given. The auxiliary trajectory denoted $(\bfX'_p)_{p\geq 0}$ is the random process constructed as follows:
\begin{itemize}
\item If $\bfb(0)=0$, $\bfX'_0$ is independent of $\bfX$ and distributed as $\bfX_0$; if $\bfb(0)=1$, $\bfX'_0=\bfX_0$. 
\item For $p \geq 1$:
\begin{equation}\label{eq:pair}
\begin{cases}
\text{if\quad} \bfb(p) = 0, \, & \bfX'_{p} \sim M_p\pa{\bfX'_{p-1}, \, . \,},  \\
\text{else if\quad  } \bfb(p) = 1, \, & \bfX'_p = \bfX_p.
\end{cases}
\end{equation}
\end{itemize}
In other words, $(\bfX_p,\bfX'_p)_{p\geq 0} $ is the Markov chain with initial condition $\Law(\bfX_0) \otimes \Law(\bfX_0)$ if $\bfb(0)=0$, $\bfX_0 = \bfX'_0 $ if $\bfb(0)=1$, and probability transition from time $p-1$ to time $p$ defined by:
\[
\bfb(p) (M_p \otimes M_p) C  + (1- \bfb(p)) M_p \otimes M_p .
\]
The dependence on the coalescence plan will be highlighted with a sub-script in averages as follows: $\bbE_{\bfb}$.
\end{Def}




We can now define second order averages.
\begin{Def}[Second order Feynman-Kac averages] 
Second-order Feynman-Kac averages at time $n \geq 0$ associated with Markov chain $(\bfX_p)_{p \geq 0}$, coalescence plan $\bfb : \bbN \to \set{0,1}$, and weight function\footnote{The prime in $\psi'_q$ does not denote a derivative, just another function, different from $\psi_q$. Neither needs to be positive.}  pairs $(\psi_p \times G_p,\psi_p' \times G_p)_{p \geq 0}$ are defined by the following (signed) measure (symmetric and non-negative when $\psi_p=\psi'_p\geq 0$) on $\calS_n \times \calS_n$, $\Phi_n$ being a test function on $\calS_n \times \calS_n$: 
\[
\mu_{\bfb_n}(\Phi_n) := \bbE_{\bfb}  \br{ \Phi_n\pa{\bfX_n,\bfX'_n} \prod_{p=0}^{n-1} \psi_p(\bfX_{p}) G_{p}(\bfX_{p}) {\psi_p'(\bfX'_{p})} G_{p}(\bfX'_{p}) } .
\]
In order to insist on dependence on the weight and auxiliary functions we may use the notation
\[
\mu_{\bfb_n}^{(\psi \, G,\psi' \, G) } = \mu_{\bfb_n},
\]
and in the special case where $\psi = \psi'$ simply:
\[
\mu_{\bfb_n}^{(\psi \, G) } = \mu_{\bfb_n},
\]
\end{Def}

We now turn to the definition of the associated semi-group.
\begin{Def}[Second order semi-group]\label{def:pair_sg}
To each $q,p$ with $0 \leq q \leq p $, the semi-group on particle pairs associated with second order Feynman-Kac averages is defined by:
\[ \qpair_{q,p}(\Phi_p)(\bfx_q,\bfx_q') := 
\bbE_{\bfb}  \br{ \Phi_p\pa{\bfX_p,\bfX'_p} \prod_{r=q}^{p-1} \psi_r(\bfX_{r}) G_{r}(\bfX_{r}) \psi'_r(\bfX'_{r}) G_{r}(\bfX'_{r})  \; \middle| \;  \bfX_q = \bfx_q , \bfX'_q = \bfx'_q}
\]
It can be defined equivalently by
\[ 
\qpair_{q,q+1}(\Phi_{q+1})(\bfx_q,\bfx_q')=\psi_q(\bfx_q)\psi'_q(\bfx_q')G_q(\bfx_q)G_q(\bfx_q') \times  M_{q+1}^{\otimes 2}(\bfb(q+1) C + (1-\bfb(q+1)) \Id )( \Phi_{q+1})(\bfx_q,\bfx_q').
\]
and the semi-group property
\[
\qpair_{q,p} = \qpair_{q,q+1}  \ldots  \qpair_{p-1,p} .
\]
\end{Def}



\begin{Rem} 
To each $q,p$ with $0 \leq q \leq p $, the single particle Feynman-Kac semi-group is defined as a kernel from $\calS_{q}$ to $\calS_{p}$ by
\begin{equation}
\label{eq:semigroup}
\calQ_{q,p}(\ph_p)(\bfx_q) := \bbE \br{ \ph_p\pa{\bfX_p} \prod_{m=q}^{p-1} \psi_m(\bfX_{m}) G_{m}(\bfX_{m})  \; \middle| \;  \bfX_q = \bfx_q },
\end{equation}
with the convention $\calQ_{p,p} = \Id$. The latter satisfies the semi-group property $\calQ_{q,m} \calQ_{m,p} = \calQ_{q,p} $. 

If now $0\leq p_1 < \ldots < p_{\abs{\bfb_n}}$ denote the coalescence times associated with a coalescence plan $\bfb_n \in \set{0,1}^{n+1}$, it is straightforward to check that:
    \begin{equation} \label{mubcoal}
\mu^{(\psi G)}_{\bfb_n} =  \eta_0^{\otimes 2}\qpair_{0,n} = \eta_0^{\otimes 2} \calQ_{0,p_1}^{\otimes 2} C \calQ_{p_1,p_2}^{\otimes 2} C \ldots C \calQ_{p_{\abs{\bfb_n}-1},p_{\abs{\bfb_n}}}^{\otimes 2}  C \calQ_{p_{\abs{\bfb_n}},n}^{\otimes 2} .
    \end{equation}
\end{Rem}


\subsection{Sequential Monte Carlo}

Associated to a Markov $\bfX_n$ trajectory and a sequence of weight functions $(G_p)_{p\geq 0}$, we next consider a standard SMC method estimating Feynman-Kac averages of the form
$\bbE \br{ \ph_p(\bfX_p) \prod_{q=0}^{p-1} G_q(\bfX_q)}$. We restrict to SMC schemes consisting of the succession of a multinomial re-sampling step followed by independent mutations performed with the Markov transitions $(M_p)_{p \geq 0}$.

\begin{Def}[SMC with multinomial re-sampling]  The output of a SMC method is a Markov chain whose states at time indices $p=0, \ldots ,n$ consist of a particle system (or sample) on $\calS_{p}$ denoted
$$ \pa{ \bfX^i_p }_{1\leq i \leq N} \in \calS_{p}^N. $$ 
The sum of the weights will be denoted by
$$
\overline G_ p :=  \sum_{k=1}^N G_p(\bfX^k_p) .
$$

At time $p=0$, the particles are i.i.d. with law $\eta_0=\gamma_0=\Law(\bfX_0)$. The particle system is then generated sequentially for $p\geq 0$ according to the following Markovian probability transition from time $p$ to time $p+1$: 
\begin{itemize}
     \item  For each $i=1 \ldots N$, the {index at time $p$ of the direct ancestor (parent)} of particle $i$ denoted $\calP_{p}[i]$ is independently drawn according to the same multinomial distribution defined by  $\sum_{k=1}^N \frac{G_p(\bfX^k_p)}{\overline G_ p} \delta_k$ . We then set $\bfX^i_{p+1/2} = \bfX^{\calP_p[i]}_{p} $.
    \item $\bfX^i_{p+1}$ are independently drawn for $i=1 \ldots N$ according to $M_{p+1}(\bfX^i_{p+1/2}, \, . \,).$
\end{itemize}

The natural filtration generated by the above system is defined at time $p$ by
\[
\calF^N_p := \sigma\pa{ \bfX^i_0,\bfX^i_q,\calP_{q-1}[i], \, 1\leq i \leq N, \, 1 \leq q \leq p  },
\]
in which we stress that the labels of parents of particles must be included. In short, conditionally on $ \calF^N_p $, the $(\bfX^i_{p+1},\calP_{p}[i])_{1 \leq i \leq N}$ are  i.i.d. with law  $\sum_{k=1}^N \frac{G_p(\bfX^k_p)}{\overline G_ p}  M_{p+1}(\bfX_p^k, \, . \, ) \otimes \delta_k$.

\end{Def}
\begin{Rem}[Conditional exchangeability]\label{rem:exchangeability} The conditional i.i.d. property implies the following. Let $\sigma \in \mathrm{Sym}_N$ denote any permutation. Then it holds:
\[
\Law\pa{ (\bfX^{\sigma(i)}_{p+1},\calP_{p}[\sigma(i)])_{1 \leq i \leq N} \mid \calF^N_p } = \Law\pa{ (\bfX^{i}_{p+1},\calP_{p}[i])_{1 \leq i \leq N} \mid \calF^N_p } \quad \text{a.s.} .
\]
In particular any future average conditional on $\calF^N_p$ is invariant by permuting particles at time $p+1$, \textit{e.g.} $\bbE[ \Phi_n(\bfX_n^{i},\bfX_n^j )\mid \calF^N_p ] = \bbE[ \Phi_n(\bfX_n^{\sigma(i)},\bfX_n^{\sigma(j)} ) \mid \calF^N_p ] $
\end{Rem}

As usual we denote empirical distributions of particles with
\[
\eta_p^N := \frac1N \sum_{i=1}^N \delta_{\bfX^i_{p}},
\]
and Feynman-Kac averages will be estimated using the un-normalized counter part
\[
\gamma^N_n(\ph_n) : = \eta^N_n(\ph_n) \prod_{p=0}^{n-1} \eta^N_p(G_p).
\]
The following is the most basic principle underpinning SMC methods:
\begin{Pro}[(First order) unbiasedness] Let any strictly positive weight functions $(G_p)_{p \geq 0}$ be given. For any positive test function $\ph_p: \calS_{p} \to \bbR_+$ it holds:
	\[
	\bbE\br{\gamma^N_p(\ph_p)} = \bbE \br{ \ph_p(\bfX_p)G_0(\bfX_0) \ldots G_{p-1}(\bfX_{p-1})} 
	\]    
\end{Pro}
The properties of the estimators $\gamma^N_p$ and $\eta^N_p$ have been extensively studied, including for more general re-sampling schemes, see~\cite{chopin2020introduction,delmoral04a,doucet01a}. In particular consistency and $\bbL^2$-errors of order $\bigo(1/N)$ can be obtained under finiteness of the asymptotic variance studied below. A Central Limit Theorem and other asymptotic results hold with additional moment conditions on the weights.

\subsection{Variance analysis of standard SMC estimators}
In this section we express the variance and asymptotic variance of classical un-normalized SMC estimators using second-order Feynman-Kac averages. The following identity was first proven in~\cite{zbMATH05956520}. We give below a short proof for sake of completeness. 
\begin{Pro}\label{pro:square_expansion} We consider a multinomial SMC particle system generated with weight functions denoted  $(G_p)_{p \geq 0}$. Then it holds: 
\begin{equation} \label{moment2nonasymp}
        \bbE(\gamma_n^N(\ph_n)^2)=\sum_{ \bfb_n \in\{0,1\}^{n+1}} (\frac{1}{N})^{|\bfb_n|}(1-\frac{1}{N})^{|1-\bfb_n|}\mu^{(G)}_{\bfb_n}(\ph_n\otimes\ph_n),
\end{equation}
in which the second order Feynman-Kac averages $\mu^{(G)}_{\bfb_n}$ are associated with weight function pairs $(G_p,G_p)_{p \geq 0}$.
\end{Pro}
\begin{proof}
    We start with the following notation. For all empirical probability measures of the form $m=1/N\sum_{i=1}^N\delta_{x_i}$, we denote
    \begin{displaymath}
    m^{\otimes 2}=\frac{1}{N^2}\sum_{1\leq i,j \leq N} \delta_{(x_i,x_j)} ,
\end{displaymath}
and
\begin{displaymath}
    m^{\odot 2}=\frac{1}{N(N-1)} \sum_{1\leq i\neq j \leq N} \delta_{(x_i,x_j)}.
\end{displaymath}
Then for any real valued test function $\Phi$ defined on $\calS^2$, we have
\begin{eqnarray*}
    m^{\otimes 2}(\Phi)&=&\frac{1}{N^2} \sum_{1\leq i\leq N} \Phi(x_i,x_i) + \frac{1}{N^2} \sum_{1\leq i\neq j\leq N} \Phi(x_i,x_j)\\
    &=& \frac{1}{N^2} \frac{1}{N-1}\sum_{1\leq i\neq j\leq N} \Phi(x_i,x_i) + \frac{1}{N^2} \sum_{1\leq i\neq j,\leq N} \Phi(x_i,x_j)\\
    &=& \frac{1}{N} m^{\odot 2} \pa{ C \Phi } + \frac{N-1}{N} m^{\odot 2} \pa{ \Phi} 
    =m^{\odot 2}\pa{ (\frac{1}{N}C+\frac{N-1}{N} \Id) \Phi }.
\end{eqnarray*}
We can now start the proof of \eqref{moment2nonasymp}.
\begin{eqnarray*}
\gamma_n^N(\ph_n)^2&=&\gamma_n^N(1)^2\eta_n^N(\ph_n)^2\\ \\
&=&\gamma_n^N(1)^2\pa{\eta_n^{N} }^{\otimes 2}(\ph_n^{\otimes 2})\\ \\
&=&\gamma_n^N(1)^2\pa{\eta_n^{N} }^{\odot 2} \pa{ (\frac{1}{N}C+\frac{N-1}{N} \Id) \ph_n^{\otimes 2} }.
\end{eqnarray*}
Taking the conditional expectation yields (using equation (\ref{eq:semigroup}))
\begin{eqnarray*}
\bbE (\gamma_n^N(\ph_n)^2|\calF^N_{n-1})&=&\gamma_n^N(1)^2\bbE (\eta_n^N(\ph_n)^2|\calF^N_{n-1})\\ \\
&=&\gamma_n^N(1)^2\bbE(\pa{\eta_n^{N} }^{\odot 2} (\frac{1}{N}C+\frac{N-1}{N} \Id)  (\ph_n^{\otimes 2})|\calF^N_{n-1})\\ \\
&=&\gamma_{n-1}^N(1)^2 \eta_{n-1}^N(G_{n-1})^2 \frac{\pa{\eta_{n-1}^{N} }^{\otimes 2}}{\eta_{n-1}^N(G_{n-1})^2} \pa{ G_{n-1}^{\otimes 2} M_n^{\otimes 2} (\frac{1}{N}C+\frac{N-1}{N} \Id)  (\ph_n^{\otimes 2}) } \\ \\
&=&\gamma_{n-1}^N(1)^2 \pa{\eta_{n-1}^{N} }^{\odot 2} (\frac{1}{N}C+\frac{N-1}{N} \Id) \calQ_{n-1,n}^{\otimes 2}(\frac{1}{N}C+\frac{N-1}{N} \Id)  (\ph_n^{\otimes 2}).
\end{eqnarray*}
We iterate the conditioning backward in time until we get 
\begin{displaymath}
\bbE (\gamma_n^N(\ph_n)^2)=\eta_0^{\otimes 2}(\frac{1}{N}C+\frac{N-1}{N} \Id)\calQ_{0,1}^{\otimes 2}(\frac{1}{N}C+\frac{N-1}{N} \Id)\dots \calQ_{n-1,n}^{\otimes 2}(\frac{1}{N}C+\frac{N-1}{N} \Id)(\ph_n^{\otimes 2}).
\end{displaymath}
We then get \eqref{moment2nonasymp} by expanding all the factors $(\frac{1}{N}C+\frac{N-1}{N} \Id)$ and recognizing the expression (\ref{mubcoal}) for $\mu_{\bfb_n}$ in the case $\psi_p=\psi_p'= \one $.
\end{proof}

The above calculation enables to obtain classical formulas for the asymptotic variance.

\begin{Lem}[Asymptotic variance decomposition] \label{lem:asymptoticvariancedecomposition}
We consider as above a multinomial SMC particle system generated with weight functions denoted  $(G_p)_{p \geq 0}$, as well as  $ \mu_{\bfb_n}^{(G)}$ second-order Feynman-Kac measures associated with weight function pairs $(G_p,G_p)_{p \geq 0}$. We assume that the SMC estimator $\gamma^N_n(\ph_n)$ has finite second moment. Define the asymptotic variance by
\begin{align}\nonumber
\sigma_{n}^2 &:= \lim_{N \to \infty }N\left( \bbE(\gamma_n^N(\ph_n)^2) - \bbE(\gamma^N_n(\ph_n))^2 \right).
\end{align}
Then it holds:
\begin{align}\label{eq:asymptoticvar_decomp_bis}
 \sigma_{n}^2 = \sum_{p=0}^{n} \Big( \mu_{\mathbf{e}_{p,n}}^{(G)} (\ph_n\otimes\ph_n)-\mu_{\mathbf{0}_n}^{(G)} (\ph_n\otimes\ph_n) \Big),
\end{align}
in which $\mathbf{e}_{p,n}$ denotes a $1$-coalescence plan, with coalescence at time $p$
\[
\mathbf{e}_{p,n}(q) = 1 \text{ iff } q=p ,
\]
and $\mathbf{0}_n$ is the $0$-coalescence plan ($\mathbf{0}_n(q) = 0$ for all $q$).
\end{Lem}
\proof{
Since $\bbE(\gamma^N_n(\ph_n))^2=\gamma_n(\ph_n)^2=\mu_{\mathbf{0}_n}^{(G)}$, we have 
\begin{align*}
\sigma_{n}^2 &= \lim_{N\to \infty } N \left(\sum_{\bfb_n\in\{0,1\}^{n+1} } (\frac{1}{N})^{|\bfb_n|}(1-\frac{1}{N})^{|1-\bfb_n|}\mu_{\bfb_n}^{(G)}(\ph_n\otimes\ph_n) - \gamma_n^2(\ph_n)\right)\\
&= \lim_{N\to \infty }  \sum_{p=0}^n \left( (1-\frac{1}{N})^{n}\mu_{\mathbf{e}_{p,n}}^{(G)}(\ph_n\otimes\ph_n)\right)+ N ((1-\frac{1}{N})^{n+1} - 1)\mu_{\mathbf{0}_n}^{(G)}(\ph_n\otimes\ph_n)+ \bigo(N^{-1})\\
&=\sum_{p=0}^n \left( \mu_{\mathbf{e}_{p,n}}^{(G)}(\ph_n\otimes\ph_n) - \mu_{\mathbf{0}_n}^{(G)}(\ph_n\otimes\ph_n) \right)
\end{align*} 
where  we used the expansion $ (1-\frac{1}{N})^{n+1} = 1-\frac{(n+1)}{N}+O(N^{-2})$. $\square$
}

\section{Second order estimators}\label{sec:estim_main}

\subsection{SMC lineages}

In this work we also need to track the index of ancestors.

\begin{figure}[h!]
\begin{center}
\begin{tikzpicture}		
    \node [above right,inner sep=0] (image) at (0,0) {\includegraphics[width=15cm]{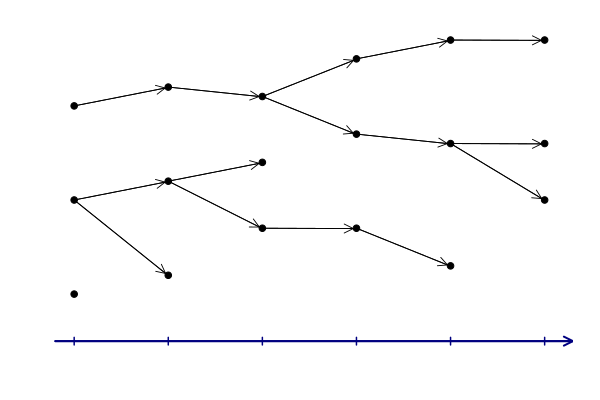}};
				
        \begin{scope}[
            x={($0.1*(image.south east)$)},
            y={($0.1*(image.north west)$)}]

            \node[above, black, fill=white] at 
            (8.9,9.2){$\bfK^{i}_5(5)=i$}; 
            \node[above, black, fill=white] at 
            (7.5,9.1){$\bfK^{i}_5(4)$};
            \node[above, black, fill=white] at 
            (5.9,8.8){$\bfK^{i}_5(3)$};
            \node[above, black, fill=white] at 
            (4.3,7.9){$\begin{array}{l} \mathbf{K}^{i}_5(2) = \\ \quad \mathbf{K}^{j}_5(2)
\end{array}$};
            \node[above, black, fill=white] at 
            (2.8,8.){$\begin{array}{l} \mathbf{K}^{i}_5(1) = \\ \quad \mathbf{K}^{j}_5(1)
\end{array}$};
            \node[above, black, fill=white] at 
            (1.1,7.5){$\begin{array}{l} \mathbf{K}^{i}_5(0) = \\ \quad \mathbf{K}^{j}_5(0)
\end{array}$};
            \node[above, black, fill=white] at 
            (8.9,6.8){$\bfK^{j}_5(5) = j$}; 
            \node[above, black, fill=white] at 
            (7.5,6.8){$\bfK^{j}_5(4)$};
            \node[above, black, fill=white] at 
            (5.9,6.9){$\bfK^{j}_5(3)$};
            
            \node[below, black, fill=white] at 
            (1.2,1.2){$p=0$};
            \node[below, black, fill=white] at 
            (2.83,1.2){$1$};
            \node[below, black, fill=white] at 
            (4.38,1.2){$2$};
            \node[below, black, fill=white] at 
            (5.93,1.2){$3$};
            \node[below, black, fill=white] at 
            (7.48,1.2){$4$};
            \node[below, black, fill=white] at 
            (9.1, 1.2){$n=5$};
            
        \end{scope}
\end{tikzpicture}
    \caption{\label{fig:SMC} Genealogical tree of a SMC particle system with $N=3$ particles and time horizon $n=5$. The picture provides the labels of the lineages of the two particles labeled $i$ and $j$ at time $n=5$. Bullets represent the particles states $\{ \bfX^i_p \}_{1\leq i \leq N, \, 0 \leq p \leq n}$, and arrows represent the (parent $ \to$ offspring) relationship between two consecutive times.}
\end{center}
\end{figure}

\begin{Def}[Lineages] Let an horizon time $n$, a coalescence plan $b$, and a realisation of a multinomial SMC particle system $(\bfX_n^i)_{1 \leq i \leq N}$ be given. For each time $0 \leq p \leq n$ and each particle label $1\leq i \leq N$, we denote by 
\[
\bfK_n^i(p) \in \set{1, \ldots,N}
\]
the label of the ancestor at time $p \leq n$ of the particle with label $i$ considered at time $n$. More precisely, consider the multinomial re-sampling step at times $p \to p+1/2$, and denote by $
	\calP_{p}[k]\in \set{1, \ldots,N} 
	$ the index at time $p$ of the parent of particle $k$ at time $p+1$. Then it holds for each $p\geq 0$: $$\bfK_n^i(p) := \calP_{p}\br{\bfK_n^i(p+1)}$$ with initialization $$\bfK_n^i(n)  := i. $$
\end{Def}
\begin{Rem} It is important to keep in mind that for $p < n$, $\bfK_n^i(p)$ is $\calF^N_n$ and \emph{not} $\calF^N_p$ measurable. 

The fact the ancestor at time $q \leq p$ of the ancestor at time $p\leq n$ is the ancestor at time $q$ of particle at time $n$ writes formally as:
\[
\bfK_n^i(q) = \bfK_p^{\bfK_n^i(p)}(q) .
\]

The sequence 
\[
(\bfX_0^{\bfK_n^i(0)},\bfX_1^{\bfK_n^i(1)}, \ldots , \bfX_n^{i})
\]
form the states of the ancestor line of particle $i$ at time $n$. We provide in Figure~\ref{fig:SMC} a schematic picture of the tree that is useful to keep in mind.
\end{Rem}
We can then rigorously define the coalescence event between two lineages.

\begin{Def}[Coalescence] The lineages  (considered backwards in time) of two individuals with labels $1 \leq i_1 , i_2 \leq N$ at time $n_1$ and $n_2$ respectively are said to \emph{be coalescing} at time $p \leq \min(n_1,n_2)$ if and only if their last common ancestor dates back to exactly time $p$. Formally:
$
\bfK_{n_1}^{i_1}(p) = \bfK_{n_2}^{i_2}(p)$ and $\bfK_{n_1}^{i_1}(p+1) \neq \bfK_{n_2}^{i_2}(p+1)$. Note that the case of a single particle, that is $p=\min(n_1,n_2)$, is also called a coalescence.
\end{Def}
The coalescences of the SMC genealogical tree are known to be important for the performance of the SMC. In \cite{zbMATH07711483} it is shown that, for various resampling schemes including Multinomial,  the SMC genealogical tree suitably renormalized and after a time change, converges for large $N$ to Kingman's coalescent. 

\subsection{Definition of the second-order estimators}\label{sec:second_estim}
In this section, we consider a time horizon $n$, a coalescence plan $\bfb_n:\llbracket 0 , n \rrbracket \to \set{0,1}$ with associated coalescence times  $0\leq p_1 < \ldots < p_{\abs{\bfb_n}}$, and a realisation of a multinomial SMC particle system $(\bfX_n^i)_{1 \leq i \leq N}$ with weights $(G_p)_{0\leq p \leq n}$.

In the estimator description detailed below,
\begin{itemize}

\item The two labels $i$ and $j$ will index particles \emph{considered at horizon time $n$},
\item The labels $j_\alpha$, where $\alpha$ index the successive coalescences, will index particles \emph{considered at time $p_{\alpha} -1 $} where $p_\alpha$ is the $\alpha$-th coalescence.
\end{itemize}

\begin{figure}[H]
\begin{center}
\begin{tikzpicture}		
    \node [above right,inner sep=0] (image) at (0,0) {\includegraphics[width=15cm]{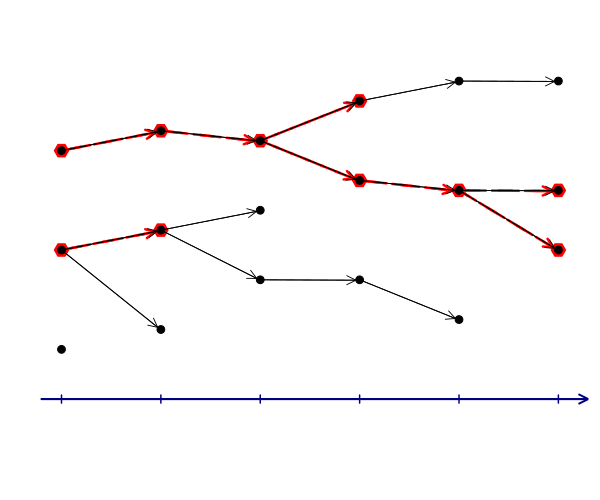}};
				
        \begin{scope}[
            x={($0.1*(image.south east)$)},
            y={($0.1*(image.north west)$)}]

            \node[above, black,fill=white] at (9.3,6.4){$i$}; 
            \node[above, black,fill=white] at (9.3,4.3){$j$};

            \node[above,black,fill=white] at (7.7,6.3){$\times \psi_{4} \, {\psi_4}'$};

            \node[above,black,fill=white] at (6.0,6.6){$\times \psi_{3}$};
            
            \node[above,black,fill=white] at (6.1,8.1){$\times \frac{G_{3}}{\overline{G}_{3}} \psi'_{3}$};
            \node[below,black,fill=white] at (6.1,7.9){ $j_{2}$ };

            \node[above,black,fill=white] at (4.4,7.5){$\times \psi_{2}\psi_2'$};

            \node[above,black,fill=white] at (2.8,7.5){$\times \psi_{1}$};

            \node[above,black,fill=white] at (1.2,7.2){$\times \psi_{0}$};

            \node[below,black,fill=white] at (3.,5.1){ $j_{1}$ };
            
            \node[above,black,fill=white] at (2.7 ,5.6){ $\times \frac{G_{1}}{\overline{G}_{1}} \psi'_{1}$};
            
            \node[above,black,fill=white] at (1.1,5.2){$\times \psi'_{0}$};

            \node[below, black, fill=white] at 
            (1.2,1.2){$0$};
            \node[below, black, fill=white] at 
            (2.83,1.2){$1$};
            \node[below, black, fill=white] at 
            (4.38,1.2){$p_1=2$};
            \node[below, black, fill=white] at 
            (5.93,1.2){$3$};
            \node[below, black, fill=white] at 
            (7.48,1.2){$p_2=4$};
            \node[below, black, fill=white] at 
            (9.1, 1.2){$n=5$};
            
        \end{scope}
\end{tikzpicture}
    \caption{\label{fig:SMC_estim} Diagrammatic representation of the estimator $\mu^{N}_{\bfb_n}$ defined in~\eqref{eq:def_estim_1}, in the specific case $N=3$, $n=5$ and coalescence plan $\bfb_n = (0,0,1,0,1,0)$ with two coalescence times $p_1=2$ and $p_2=4$. The estimator is an empirical measure involving a sum over {\color{red} sub-trees} (in red in the picture) of the following form: the main pair particle with labels $(i,j)$ at time $n$ must form a (maximal) {\color{red} $(- \!\!\! <)$-shaped sub-tree} with coalescence at the latest coalescence time $p_2$ (the indicator $\bfI^{i,j}_{n}$ in~\eqref{eq:def_estim_1}). 
    A particle with label $j_2$ at time $p_2-1$ must form an additional {\color{red} branch} coalescing at the previous coalescence time $p_1$ (the indicator $\bfI^{i,j_2}_{n,1}$ in~\eqref{eq:A}). A particle $j_1$ at time $p_1-1$ must form a disjoint non-coalescing {\color{red}$(-)$-shaped sub-tree} ending at time $0$ (the indicator $\bfI^{i,j_1}_{n,0}$ in~\eqref{eq:A}). The sub-trees are weighted according to the decoration shown in the picture, in which functions are evaluated according to the particles' states, \textit{e.g.} $G_{1}(\bfX_1^{j_1})  \psi'_{1}(\bfX_1^{j_1}) /{\overline{G}_{1}} $ for particle $j_1$ at time $1$. Finally, this sum has a global normalization weight given by $(1/N)^{-|\bfb_n|}(1-1/N)^{-|1-\bfb_n|}\gamma_n^N(1)^2 (1/N^2)$ with $\abs{\bfb_n} = 2$ here. }
\end{center}
\end{figure}

We give in Figure~\ref{fig:SMC_estim} below a diagrammatic description of the estimator $\mu^N_{\bfb_n}$ of interest.

\paragraph{Definition of the estimator}
The estimator of $$\mu_{\bfb_n} = \mu_{\bfb_n}^{(\psi \, G , \psi' G )}  $$ for any auxiliary functions $(\psi_q,\psi'_q)_{q \geq 0}$ is then defined as the following weighted empirical measure: 

\begin{align}\label{eq:def_estim_1}
\mu_{\bfb_n}^N\pa{\Phi_n} = \mu_{\bfb_n}^{N,(G,\psi,\psi')}\pa{\Phi_n}:=  &    \frac{1}{N^2} \sum_{i,j=1}^N \calA^i_{n} \bfI^{i,j}_{n} \bfPsi^{i,j}_n \Phi_n(\bfX^i_n,\bfX^j_n),
\end{align}
where in the above:
\begin{itemize}
\item The term $\bfPsi^{i,j}_n$ contains the auxiliary functions computed on the lineages of particles $i$ and $j$ between the last coalescence and the final time (the time interval $\llbracket p_{\abs{\bfb_n}}, n-1 \rrbracket$):
\[
\bfPsi^{i,j}_n := \prod_{q = p_{\abs{\bfb_n}}}^{n - 1} \psi_q \pa{\bfX_q^{\bfK^i_n(q) }} \psi'_q \pa{\bfX_q^{\bfK^j_{n}(q) }}.
\]
The above product starts at $q=0$ if there is no coalescence in the plan ($\abs{\bfb_n}=0$). Occasionally, we may use variant on the time interval $\llbracket p_{\abs{\bfb_n}}, n \rrbracket$:
\[
\bfPsi^{i,j}_{n,\abs{{\bfb_n}}}:= \bfPsi^{i,j}_n  \times \psi_n \pa{\bfX_n^{i}} \psi'_n \pa{\bfX_n^{j}}
\]
in accordance with the description of the factor $\mathcal A^i_n$ below.
\item The term $\bfI^{i,j}_{n}$ is the indicator of the event "the coalescence of the two particles $i$ and $j$ at time $n$ exactly happens at the (last) coalescence time $p_{\abs{\bfb_n}}$":
\[
\bfI^{i,j}_{n} :=  \one_{\bfK^i_n(p_{\abs{\bfb_n}}) = \bfK^j_{n}(p_{\abs{\bfb_n}})  } \,
\one_{\bfK^i_n(p_{\abs{\bfb_n}} +1 ) \neq \bfK^j_n(p_{\abs{\bfb_n}} +1 )} .
\]
This describes fully the coalescence structure on the time interval $\llbracket p_{\abs{\bfb_n}}, n \rrbracket$. Consistently, $\bfI^{i,j}_{n} := \one_{i  = j}$ if the last coalescence happens at time $n$ ($\bfb_n(n) = 1$), while $\bfI^{i,j}_{n} := \one_{\bfK^i_n(0) \neq \bfK^j_n(0)}$ if there is no coalescence in the plan.  Occasionally, we may use variant on the time interval $\llbracket p_{\abs{\bfb_n}}, n \rrbracket$:
\[
\bfI^{i,j}_{n,\abs{\bfb_n}} := \bfI^{i,j}_{n}
\]
in accordance with the description of the factor $\mathcal A^i_n$ below.
\item The term $\calA^i_{n}$ is a random factor that simultaneously takes into account: i) the genealogies (seen from particle $i$) that coincides with the plan $\bfb_n$, and ii) the remaining auxiliary observables. It can be decomposed as:
\begin{equation}\label{eq:A}
\calA^i_{n} :=(1/N)^{-|\bfb_n|}(1-1/N)^{-|1-\bfb_n|}\gamma_n^N(1)^2\prod_{\alpha=1}^{|\bfb_n|}\sum_{j_{\alpha}=1}^N \mathbf{G}_{p_{\alpha} -1}^{j_{\alpha}} \mathbf{I}_{n,\alpha-1}^{i,j_{\alpha}} \mathbf{\Psi}_{n,\alpha-1}^{i,j_{\alpha}}.
\end{equation}
In the above:
\begin{itemize}
\item $\alpha = 1 \ldots |\bfb_n|$ ranges over all coalescences in $\bfb_n$.
\item The weighted sums $\sum_{j_{\alpha}=1}^N \mathbf{G}_{p_{\alpha} -1}^{j_{\alpha}}$ is the multinomial distribution at time $p_{\alpha}-1$ with the same weights as used in the SMC simulation:
\begin{equation}\label{eq:G}
    \mathbf{G}^{j_\alpha}_{p_{\alpha}-1} := \frac{G_{p_{\alpha} - 1}
    \pa{ \bfX^{j_\alpha}_{p_{\alpha} - 1 }} }{\overline G_{p_{\alpha} - 1}}.
\end{equation}
In the special case $p_1=0$ of a first coalescence  happening at time $0$, one may set by convention $\mathbf{G}^{j_\alpha}_{-1} = 1/N$ (Nota Bene: the terms $\bfI_{n,0}$ and $\bfPsi_{n,0}$ for $p_1=0$ will be consistently set to $1$ below anyway).
\item The term $\bfPsi^{i,j_\alpha}_{n,\alpha-1}$ contains the auxiliary observables computed on the lineages of particles $i$ (label at time $n$) and $j_\alpha$ (label at time $p_{\alpha}-1$) between the coalescence $\alpha-1$ and $\alpha$ on the time interval $$\llbracket p_{\alpha-1}, p_{\alpha} -1 \rrbracket,$$
that is:
\begin{equation}\label{eq:Psi}
    \mathbf{\Psi}^{i,j_\alpha}_{n,\alpha-1} := \prod_{q = p_{\alpha-1}}^{p_{\alpha} - 1} \psi_q \pa{\bfX_q^{\bfK^i_n(q) }} \psi'_q \pa{\bfX_q^{\bfK^{j_\alpha}_{p_{\alpha} - 1}(q) }},
\end{equation}
in which the product starts at $q=p_0:=0$ for the first coalescence $\alpha=1$. Consistently, one sets $\mathbf{\Psi}^{i,j_1}_{n,0} = 1$ if this first coalescence happens at time $p_1=0$.
\item For $\alpha = 2 \ldots \abs{\bfb_n}$, the term $\mathbf{I}_{n,\alpha-1}^{i,j_{\alpha}}$ is the indicator of the event that the lineages of particles $i$ (label at time $n$) and $j_\alpha$ (label at time $p_{\alpha} -1$) exactly match the restriction of the coalescence plan (of the form $(1,0, \ldots,0)$) on the time interval \[
\llbracket p_{\alpha-1} , p_{\alpha} -1  \rrbracket,  \] that is:
\begin{equation}\label{eq:I}
\mathbf{I}^{i,j_\alpha}_{n,\alpha-1} := 
\one_{\bfK^i_n(p_{\alpha-1}) = \bfK^{j_\alpha}_{p_{\alpha}-1}(p_{\alpha-1})  } \,
\one_{\bfK^i_n(p_{\alpha-1} +1 ) \neq \bfK^{j_\alpha}_{p_{\alpha}-1}(p_{\alpha-1} +1 ) . }
\end{equation}
The above contains in particular the indicator of the $\alpha-1$-th coalescence.
Consistently, in the special case $\alpha =1$, the restriction of the coalescence plan on the time interval $\llbracket 0 , p_{1} -1  \rrbracket$  becomes of the form $(0, \ldots ,0)$, and one sets
$$\mathbf{I}^{i,j_1}_{n,0} := \one_{\bfK^i_n(0) \neq \bfK^{j_{1}}_{p_{1}-1}(0)}, $$  
with $\mathbf{I}^{i,j_1}_{n,0} := 1 $ in the dummy special case of a first coalescence at $p_1=0$. In the same way, in the special case of two consecutive coalescences $p_{\alpha-1} =p_{\alpha}-1 $, the restriction of the coalescence plan reduces to the form $1 \in \set{0,1}$ and 
$\mathbf{I}^{i,j_\alpha}_{n,\alpha-1} := 
\one_{\bfK^i_n(p_{\alpha}-1) = j_\alpha } $.

\end{itemize}
\end{itemize}

Few remarks:
\begin{Rem}[Weighted average over secondary lineages] The product in~\eqref{eq:A} defining $\calA^i_n$ can be straightforwardly rewritten as:
\begin{align}
\prod_{\alpha=1}^{|\bfb_n|}\sum_{j_{\alpha}=1}^N \mathbf{G}_{p_\alpha -1}^{j_{\alpha}} \mathbf{I}_{n,\alpha-1}^{i,j_{\alpha}} \mathbf{\Psi}_{n,\alpha-1}^{i,j_{\alpha}}
= \sum_{j_1=1}^N \mathbf{G}^{j_1}_{p_1-1}  \ldots \sum_{j_{\abs{\bfb_n}} = 1}^N \mathbf{G}^{j_{\abs{\bfb_n}}}_{p_{\abs{\bfb_n}}-1} 
\br{ \mathbf{I}^{i,j_1}_{n,0}\ldots \mathbf{I}^{i,j_{\abs{\bfb_n}}}_{n,\abs{\bfb_n}-1} \mathbf{\Psi}^{i,j_1}_{n,0}\ldots \mathbf{\Psi}_{n,\abs{\bfb_n}-1}^{i,j_{\abs{\bfb_n}}} }
\end{align}
which has the following interpretation. Conditionally on a realization of the particle system, the average
$
\sum_{j_1=1}^N  \ldots \sum_{j_{\abs{\bfb_n}} = 1}^N \mathbf{G}^{j_1} \ldots \mathbf{G}^{j_{\abs{\bfb_n}}}   \br{ \,   . \, }
$
is obtained by sampling $\abs{\bfb_n}$ independent labels multinomially distributed according to the particle weights at times $p_{\alpha}-1$ for $\alpha=1 \ldots \abs{\bfb_n}$.
Using the notation $\bfI_{n}=\bfI_{n,\abs{\bfb_n}}$ as well as $\mathbf{\Psi}_{n,\abs{\bfb_n}}^{i,j} = \mathbf{\Psi}_{n}^{i,j} \times \psi_n(\bfX^i_n) \psi'_n(\bfX^{j}_n) $, the estimator can be written as:

\begin{align*}\label{eq:def_estim_2}
 & \mu_{\bfb_n}^N\pa{\psi_n \otimes \psi'_n} := (1/N)^{-|\bfb_n|}(1-1/N)^{-|1-\bfb_n|}\gamma_n^N(1)^2 \\
& \qquad \times \sum_{j_1=1}^N \mathbf{G}^{j_1}_{p_1-1}  \ldots \sum_{j_{\abs{\bfb_n}} = 1}^N \mathbf{G}^{j_{\abs{\bfb_n}}}_{p_{\abs{\bfb_n}}-1} \frac1N \sum_{i=1}^N \sum_{j=1}^N \frac1N 
\br{ \mathbf{I}^{i,j_1}_{n,0}\ldots \mathbf{I}^{i,j_{\abs{\bfb_n}}}_{n,\abs{\bfb_n}-1}\mathbf{I}^{i,j}_{n,\abs{\bfb_n}} \mathbf{\Psi}^{i,j_1}_{n,0}\ldots \mathbf{\Psi}_{n,\abs{\bfb_n}-1}^{i,j_{\abs{\bfb_n}}}\mathbf{\Psi}_{n,\abs{\bfb_n}}^{i,j}. }
\end{align*}

\end{Rem}
{\begin{Rem}[$0$- and $1$-coalescence estimators] For the reader's convenience, we write explicitly the two cases used for asymptotic variances. For the $0$-coalescence plan $\mathbf{0}_n$:
\[
\mu^N_{\mathbf{0}_n}(\Phi_n) = \pa{\frac{N}{N-1}}^{n+1}\gamma^N_n(1)^2\,\frac{1}{N^2}\sum_{i,j=1}^N \one_{\bfK^i_n(0)\neq \bfK^j_n(0)} \prod_{q=0}^{n-1}\psi_q\pa{\bfX_q^{\bfK^i_n(q)}}\psi'_q\pa{\bfX_q^{\bfK^j_n(q)}}\,\Phi_n(\bfX^i_n,\bfX^j_n).
\]
For the $1$-coalescence plan $\mathbf{e}_{p,n}$ with $1\leq p \leq n$:
\begin{align*}
\mu^N_{\mathbf{e}_{p,n}}(\Phi_n) = {} & \pa{\frac{N}{N-1}}^{n}\gamma^N_n(1)^2\,\frac{1}{N}\sum_{i,j,j_1=1}^N \frac{G_{p-1}\pa{\bfX^{j_1}_{p-1}}}{\overline G_{p-1}}\, \one_{\bfK^i_n(0)\neq \bfK^{j_1}_{p-1}(0)}\,\bfI^{i,j}_n \\
& \times \prod_{q=0}^{p-1}\psi_q\pa{\bfX_q^{\bfK^i_n(q)}}\psi'_q\pa{\bfX_q^{\bfK^{j_1}_{p-1}(q)}} \prod_{q=p}^{n-1}\psi_q\pa{\bfX_q^{\bfK^i_n(q)}}\psi'_q\pa{\bfX_q^{\bfK^j_n(q)}}\,\Phi_n(\bfX^i_n,\bfX^j_n),
\end{align*}
where $\bfI^{i,j}_n=\one_{\bfK^i_n(p)=\bfK^j_n(p)}\one_{\bfK^i_n(p+1)\neq\bfK^j_n(p+1)}$ for $p<n$ and $\bfI^{i,j}_n=\one_{i=j}$ for $p=n$. For $p=0$, the sum over $j_1$, the indicator and the first product are simply removed.
\end{Rem}}
\begin{Rem}[Notation of the estimator]
    The notation $\mu_{\bfb_n}^{N,(G,\psi,\psi')}$ underlines the fact that the considered SMC particle system has been constructed with selection weights $(G_p)_{p \geq 0}$ and that auxiliary functions $(\psi_p,\psi'_p)_{p \geq 0}$ are used in the estimator. This will turn out to be useful in Section~\ref{sec:appli}.
\end{Rem}

\subsection{Expansion of squares and non-asymptotic variance estimation}

In~\cite{zbMATH06991022} (Section~$4$, Equation~$(12)$), a generalization of Proposition~\ref{pro:square_expansion} is provided using the estimators of the second-order averages.
\begin{Lem} We consider a SMC performed with $(G_q)_{q \geq 0}$ selection weights, and restrict to unit auxiliary functions $\psi_q = \psi'_q =1$ for all $q \geq 0$. Then it holds:
\begin{equation} \label{squarenonasymptp}
        \gamma_n^N(\ph_n)^2 =\sum_{ \bfb_n \in\{0,1\}^{n+1}} (\frac{1}{N})^{|\bfb_n|}(1-\frac{1}{N})^{|1-\bfb_n|}\mu^{N,(G,1,1)}_{\bfb_n}(\ph_n\otimes\ph_n),
\end{equation}
\end{Lem}
\begin{proof}[Sketch of proof] Since the result is already known we only sketch how to obtain it within our notation system. For each time $q = 0 \ldots n$, we introduce a particle index $l_q= 1 \ldots N$ and write in the definition of the second-order estimators the sum over auxiliary branches using :
\[
\sum_{j_1=1}^N \mathbf{G}^{j_1}_{p_1-1}  \ldots \sum_{j_{\abs{\bfb_n}} = 1}^N \mathbf{G}^{j_{\abs{\bfb_n}}}_{p_{\abs{\bfb_n}}-1} f(j_1, \ldots , j_{\abs{\bfb_n}}) =  {\sum_{l_{-1}=1}^N \mathbf{G}^{l_{-1}}_{-1} \sum_{l_0=1}^N \mathbf{G}^{l_0}_{0}  \ldots \sum_{l_{n-1} = 1}^N \mathbf{G}^{l_{n-1}}_{n-1} f(l_{p_1-1}, \ldots , l_{p_{\abs{\bfb_n}}-1})}
\]
valid for any $f$ {(with the convention $\mathbf{G}^{l}_{-1}=1/N$)}. Then remark that the complete indicator in the expression of the estimator is re-written as:
\[
\calI_{\bfb_n}({l_{-1}}, \ldots, l_{n-1},i,j) := \mathbf{I}^{i,l_{p_1{-1}}}_{n,0}\ldots \mathbf{I}^{i,l_{p_{\abs{\bfb_n}}{-1}}}_{n,\abs{\bfb_n}-1}\mathbf{I}^{i,j}_{n,\abs{\bfb_n}} .
\]
For a given realisation of the SMC, we now consider the following construction. We pick $i$ and $j$ two particles at time $n$, as well as a given sequence ${l_{-1}}, l_0, \ldots , l_{n-1}$ of particle indices for each time from $0$ to $n-1$ {(plus a dummy index $l_{-1}$)}. We then look in the SMC genealogical tree for the last common ancestor of $i,j$, and denote the associated coalescence time $\overleftarrow{P}_1$. We then pick particle $l_{\overleftarrow{P}_1{-1}}$ and look for the last common ancestor with $i$ with coalescence time $\overleftarrow{P}_2$, and so on until time $0$. This yields a single well defined random coalescence plan, and, by construction, $\calI_{\bfb_n}({l_{-1}}, \ldots, l_{n-1},i,j) = 1$ if and only if this plan exactly matches $\bfb_n$, that is $\bfb_n(p) =1$ if and only if $p \in \set{\overleftarrow{P}_1, \ldots }$. As a consequence it holds:
\[
\sum_{\bfb_n \in \set{0,1}^{n+1}} \calI_{\bfb_n}({l_{-1}}, \ldots, l_{n-1},i,j) = 1 ,
\]
and summing with weights over the indices ${l_{-1}}, \ldots, l_{n-1},i,j$ yields again $1$. The result is then straightforward.
\end{proof}

In~\cite{zbMATH06991022}, many asymptotic results are provided for the following estimator of the non-asymptotic variance of the non-normalized SMC estimator $\gamma^N_n(\ph_n)$ simply defined by:
\[
\gamma^N_n(\ph_n) ^2 - \mu_{\mathbf{0}_n}^N(\ph_n \otimes \ph_n   ) .
\]
We recover with our results unbiasedness and relative variance of order $\bigo(1/N)$ by remarking that the expansion above yields:
\begin{equation*} 
        \gamma_n^N(\ph_n)^2 = \mu^{N,(G,1,1)}_{\mathbf{0}_n}(\ph_n\otimes\ph_n) + \frac1N  \sum_{p=0}^{n}\left( \mu^{N,(G,1,1)}_{\mathbf{e}_{p,n}}(\ph_n\otimes\ph_n) - \mu^{N,(G,1,1)}_{\mathbf{0}_n}(\ph_n\otimes\ph_n)\right) + \bigo(1/N^2).
\end{equation*}

\subsection{Unbiasedness and quadratic error estimates}

We now turn to the main result of this work.
 
\begin{The}\label{theorem:martingale} Let $\bfb: \bbN \to \set{0,1}$ be a given coalescence plan, and consider a multinomial SMC particle system performed with uniformly bounded (from above) selection positive weights $(G_p)_{p\geq 0}$. Let $(\psi_p,\psi_p')_{p \geq 0}$ be any sequence of bounded (auxiliary) real-valued functions on the state spaces, and let $\qpair$ denote the associated second-order Feynman-Kac semi-group per Definition~\ref{def:pair_sg}. For each $p\geq 0$, let $\mu_{\bfb_p}^N$ denote the associated second order estimator defined in Section~\ref{sec:second_estim}. For any bounded test function $\Phi_n: \calS_n \times \calS_n \to \bbR$, the process
\[
p \mapsto \mu_{\bfb_p}^N \qpair_{p,n} (\Phi_n)
\]
is a martingale for the natural filtration $(\calF^N_p)_{p \geq 0}$ of the particle system (in which labels are carefully included). Moreover, there is a constant $C$ (depending only on $n$ and the upper bounds of $(G_p,\psi_p,\psi_p')_{p \geq 0}$) such that the above martingale's variance is bounded by $\frac{C \norm{\Phi_n}_\infty^2}{N}$
\end{The}
Which yields easily:
\begin{Cor}\label{corollary:martingale} Under the assumptions of the theorem, any second-order estimator with auxiliary functions $\mu_{\bfb_n}^{N,(G,\psi,\psi')}$ is an unbiased estimator of the second-order Feynman-Kac average $\mu_{\bfb_n}^{(\psi \, G ,\psi' \, G)}$ with variance $\Var( \mu_{\bfb_n}^{N}( \Phi_n)  ) \leq \frac{C \norm{\Phi_n}_\infty^2}{N}$.
\end{Cor}
\begin{proof}[Proof (Martingale property)]

We recall that the main estimator is given by
$$
\mu_{\bfb_n}^N(\Phi_n) := \frac{1}{N^2}  \sum_{i,j=1}^N  \calB^{i,j}_n,
$$
where we denote
$$
\calB^{i,j}_n : = \calA^i_n \bfI^{i,j}_{n} \bfPsi^{i,j}_n \Phi_n(\bfX^i_n,\bfX^j_n).
$$
We recall that $i$ and $j$ denote the indices of the particle pair at time $n$, and that if $\bfb(n) = 0$ (no coalescence at time $n$), then $\bfI^{i,j}_{n} = 0$ if $i=j$, while if $\bfb(n) =1$ then $\bfI^{i,j}_{n} = 0$ if $i \neq j$. We also remark that, by exchangeability of the multinomial re-sampling (see Remark~\ref{rem:exchangeability}), the distribution conditional on ${\cal F}^N_{n-1}$ of $\calB^{i,j}_n$ will not depend on the specific pair $(i,j)$ if $i \neq j$ on the one hand, nor on the specific particle $i$ if $i=j$ on the other hand. For those reasons, it holds for all $i,j$:
\[
\begin{cases}
\mathbb{E}[\mu_{\bfb_n}^N(\Phi_n) \mid {\cal F}^N_{n-1}] = \frac{1}{N} \mathbb{E}[  \calB^{i,i}_n \mid {\cal F}^N_{n-1}] \qquad & \text{if } \bfb(n) = 1, \\
\mathbb{E}[\mu_{\bfb_n}^N(\Phi_n) \mid {\cal F}^N_{n-1}] = (1-1/N) \mathbb{E}[  \calB^{i,j}_n \mid {\cal F}^N_{n-1}]
\qquad & \text{if } \bfb(n) = 0 \text{ and } i \neq j .
\end{cases}
\]

In order to prove the martingale property, it is sufficient to prove $\mathbb{E}[\mu_{\bfb_n}^N(\Phi_n) \mid {\cal F}^N_{n-1})] = \mu_{\bfb_{n-1}}^N(\qpair_{{n-1,}n}(\Phi_n))$ for any coalescence plan $\bfb$. 
To do so, we will distinguish four cases depending on the values of $\bfb(n)$ and $\bfb(n-1)$.

{\bf Case 1:} $\bfb(n)=\bfb(n-1)=0$. First remark that when $\bfb(n)=0$, we have 
$$
\calA^i_n=(1-1/N)^{-1} \eta^N_{n-1}(G_{n-1})^2\calA^{K^i_n(n-1)}_{n-1},
$$ 
in which $\calA^{k}_{n-1}$ is ${\cal F}^N_{n-1}$ measurable for all $k$. 

For any particle pair $i\neq j$ at time $n$, we sum over all possible respective ancestors $k$ and $l$ at time $n-1$ of $i$ and  $j$ to get:
\begin{eqnarray*}
\lefteqn{\mathbb{E}(\mu_{{\bfb_n}}^N(\Phi_n)|{\cal F}^N_{n-1})}\\
&=&(1-\frac1N) \mathbb{E}(\calA^i_n \mathbf{I}_{n}^{i,j} \mathbf{\Psi}_{n}^{i,j}\Phi_n(\bfX_n^i,\bfX_n^j)
|{\cal F}^N_{n-1})\\
&=&(1-\frac1N) \mathbb{E}(\calA^i_n \one_{K^i_n(p_{\abs{\bfb_n}})=K^j_n(p_{\abs{\bfb_n}})}\one_{K^i_n(p_{\abs{\bfb_n}}+1)\neq K^j_n(p_{\abs{\bfb_n}}+1)} \\
&&\quad \prod_{q=p_{|\bfb_n|}}^{n-1} \psi_q(\bfX_q^{K^i_n(q)})\psi'_q(\bfX_q^{K^j_n(q)}) \Phi_n(\bfX^i_n,\bfX^j_n)|{\cal F}^N_{n-1})\\
&=& (1-\frac1N) \sum_{k=1}^N \sum_{l=1}^N   \mathbb{E} \Big [ \calA^i_n 
\one_{K^i_n(p_{\abs{\bfb_n}})=K^j_n(p_{\abs{\bfb_n}})}\one_{K^i_n(p_{\abs{\bfb_n}}+1)\neq K^j_n(p_{\abs{\bfb_n}}+1)} \\
&&\prod_{q=p_{|\bfb_n|}}^{n-1} \psi_q(\bfX_q^{K^i_n(q)})\psi'_q(\bfX_q^{K^j_n(q)}) \Phi_n(\bfX^i_n,\bfX^j_n) \mid {\cal F}^N_{n-1},{K^i_n(n-1)=k},{K^j_n(n-1)=l} \Big ]\\
&&\mathbb{P}({K^i_n(n-1)=k},{K^j_n(n-1)=l}|{\cal F}^N_{n-1})\\
&=& \sum_{k=1}^N \sum_{l=1}^N \eta^N_{n-1}(G_{n-1})^2 \calA^k_{n-1} \one_{K^k_{n-1}(p_{\abs{\bfb_n}})=K^l_{n-1}(p_{\abs{\bfb_n}})}\\ &&\one_{K^k_{n-1}(p_{\abs{\bfb_n}}+1)\neq K^l_{n-1}(p_{\abs{\bfb_n}}+1)} 
 \mathbb{P}(K^i_n(n-1)=k,K^j_n(n-1)=l|{\cal F}^N_{n-1})
 \\
 &&\mathbf{\Psi}^{k,l}_{n-1} \psi_{n-1}(\bfX^k_{n-1})\psi'_{n-1}(\bfX^l_{n-1})
 M_n^{\otimes 2}(\Phi_n)(\bfX_{n-1}^k,\bfX_{n-1}^l)
\end{eqnarray*}
Moreover, multinomial re-sampling implies that: 
$$
\mathbb{P}(K^i_n(n-1)=k,K^j_n(n-1)=l|{\cal F}^N_{n-1})=
\frac{G_{n-1}(X^k_{n-1})G_{n-1}(X^l_{n-1})}{\bar G_{n-1}^2}=
\frac{G_{n-1}(X^k_{n-1})G_{n-1}(X^l_{n-1})}{N^2\eta_{n-1}^N(G_{n-1})^2}.
$$
We remark that the latter does not depend on $i$ and $j$. Moreover we note that 
$$
\one_{K^k_{n-1}(p_{\abs{\bfb_n}})=K^l_{n-1}(p_{\abs{\bfb_n}})} \one_{K^k_{n-1}(p_{\abs{\bfb_n}}+1)\neq K^l_{n-1}(p_{\abs{\bfb_n}}+1)} = \mathbf{I}_{n-1}^{k,l}.
$$
Putting all that together, we get
\begin{eqnarray*}
\lefteqn{\mathbb{E}(\mu_{\bfb_n}^N(\Phi_n)|{\cal F}^N_{n-1})}\\
&=&\frac{1}{N^2} \sum_{k=1}^N \sum_{l=1}^N \calA^k_{n-1} \mathbf{I}_{n-1}^{k,l}\mathbf{\Psi}^{k,l}_{n-1} \psi_{n-1}(\bfX^k_{n-1})\psi'_{n-1}(\bfX^l_{n-1})\\
&&\quad G_{n-1}^{\otimes 2}(\bfX^k_{n-1},\bfX^l_{n-1})M_n^{\otimes 2}(\Phi_n)(\bfX^k_{n-1},\bfX^l_{n-1})\\
&=& \mu_{\bfb_{n-1}}^N(\qpair_{{n-1,}n}(\Phi_n)),
\end{eqnarray*}
proving the martingale property.

{\bf Case 2:} $\bfb(n)=0$, $\bfb(n-1) = 1$.
We have for any $i\neq j$:
\begin{align*}
\calB^{i,j}_n & = \calA^i_{n} \one_{i\neq j}\one_{K^i_n(n-1)=K^j_n(n-1)} \psi_{n-1}(\bfX_{n-1}^{K^i_n(n-1)})\psi'_{n-1}(\bfX_{n-1}^{K^j_n(n-1)})\Phi_n(\bfX^i_n,\bfX^j_n)\\
&=\calA^i_{n} \one_{K^i_n(n-1)=K^j_n(n-1)} \psi_{n-1}(\bfX_{n-1}^{K^i_n(n-1)})\psi'_{n-1}(\bfX_{n-1}^{K^i_n(n-1)})\Phi_n(\bfX^i_n,\bfX^j_n). 
\end{align*}
Summing with index $l$ at time $n-1$ over all possible common ancestors of $i$ and  $j$, and using the same arguments as in Case~$1$, it yields:
\begin{eqnarray*}
\lefteqn{\mathbb{E}[\mu_{\bfb_n}^N(\Phi_n) \mid {\cal F}^N_{n-1} ] }\\
&=&  (1-1/N) \sum_{l=1}^N \bbE \br{ \calA^i_{n} \psi_{n-1}(\bfX_{n-1}^{l})\psi'_{n-1}(\bfX_{n-1}^{l})  \Phi_n(X^i_n,X^j_n) \mid {\cal F}^N_{n-1},{K^i_n(n-1)=K^j_n(n-1)=l} } \\
&& \times  \mathbb{P} \br{ K^i_n(n-1)=K^j_n(n-1)=l \mid {\cal F}^N_{n-1} } \\
&=& \sum_{l=1}^N \calA^l_{n-1}\eta^N_{n-1}(G_{n-1})^2
\mathbb{P}(K^i_n(n-1)=K^j_n(n-1)=l|{\cal F}^N_{n-1})\\
&&\quad \psi_{n-1}(\bfX_{n-1}^{l})\psi'_{n-1}(\bfX_{n-1}^{l}) M_n^{\otimes 2}(\Phi)(\bfX_{n-1}^{l},\bfX_{n-1}^{l})
\\
&=&\sum_{l=1}^N
\calA^l_{n-1}\eta^N_{n-1}(G_{n-1})^2
\frac{G_{n-1}(X^l_{n-1})^2}{N^2\eta_{n-1}^N(G_{n-1})^2}  \\
&& \quad \quad \psi_{n-1}(\bfX_{n-1}^{l})\psi'_{n-1}(\bfX_{n-1}^{l}) 
M_n^{\otimes 2}(\Phi)(\bfX_{n-1}^{l},\bfX_{n-1}^{l}) \\
&=& \frac{1}{N^2} \sum_{l=1}^N  \sum_{k=1}^N \one_{k=l} \calA^l_{n-1} 
G_{n-1}(X^l_{n-1})G_{n-1}(X^k_{n-1})\psi_{n-1}(\bfX_{n-1}^{l})\psi'_{n-1}(\bfX_{n-1}^{k})  \\
&&\quad M_n^{\otimes 2}(\Phi)(\bfX_{n-1}^{l},\bfX_{n-1}^{k})\\
&=& \frac{1}{N^2} \sum_{l=1}^N  \sum_{k=1}^N \calA^l_{n-1} \bfI^{k,l}_{n-1} \bfPsi^{l,k}_{n-1} \qpair_{{n-1,}n}(\Phi_n)(X^l_{n-1},X^k_{n-1})\\
&=& \mu_{\bfb_{n-1}}^N(\qpair_{{n-1,}n}(\Phi_n)).
\end{eqnarray*}
In the last three lines, we have used the fact that in the case $\bfb(n-1) = 1$, $\bfI^{k,l}_{n-1} = \one_{k=l}$ and $\bfPsi^{l,k}_{n-1}=1$. 

{\bf Case 3:} $\bfb(n)=1$, $\bfb(n-1)=0$.
By definition when $\bfb(n) =1$, it holds
$$
\calA^i_n=(\frac{1}{N})^{-1}\eta^N_{n-1}(G_{n-1})^2 \calA^{K^i_n(n-1)}_{n-1} \sum_{l=1}^N \bfG_{n-1}^l \bfI_{n,|\bfb_n|-1}^{i,l} \bfPsi_{n,|\bfb_n|-1}^{i,l}.
$$
Moreover, remarking that $\abs{\bfb_n} - 1 = \abs{\bfb_{n-1}}$ and $p_{\abs{\bfb_n}} = n$, the indicator $\bfI^{i,l}_{n,|\bfb_n|-1}$  on the time interval $$\llbracket p_{\abs{\bfb_n}-1},  p_{\abs{\bfb_n}} - 1 \rrbracket =
\llbracket p_{\abs{\bfb_{n-1}}},  n - 1 \rrbracket$$
associated with particle $i$ (time $n$) and $l$ (time $n-1$) can also be denoted : 
$$
\bfI^{i,l}_{n,|\bfb_n|-1}=\bfI^{i,l}_{n,|{\bfb_{n-1}}|}=\bfI^{K^i_n(n-1),l}_{n-1,|{\bfb_{n-1}}|} = \bfI^{K^i_n(n-1),l}_{n-1}.
$$
In the same way,
$$
\bfPsi^{i,l}_{n,|\bfb_n|-1}=\bfPsi^{K^i_n(n-1),l}_{n-1}\psi_{n-1}(\bfX_{n-1}^{K^i_n(n-1)})\psi'_{n-1}(\bfX_{n-1}^l),
$$
where in the above we recall that $\bfPsi^{k,l}_{n-1}$ encodes by definition the time interval $\llbracket p_{\abs{\bfb_{n-1}}}, n - 2 \rrbracket $. We also have
$\bfI_n^{i,l}=\one_{i=l}$ and $\bfPsi_n^{i,l}=1$.
Then, summing with index $k$ over all possible ancestor at time $n-1$ of particle $i$, 
\begin{eqnarray*}
\lefteqn{\mathbb{E}(\mu_{\bfb_n}^N(\Phi_n)|{\cal F}^N_{n-1})}\\
&=& \frac{1}{N} \mathbb{E}(\calA^i_n  \Phi_n(\bfX^i_n,\bfX^i_n)|{\cal F}^N_{n-1})\\
&=& \eta^N_{n-1}(G_{n-1})^2 \sum_{k=1}^N \mathbb{E} \Big [ \calA^{K^i_n(n-1)}_{n-1} \Big (  \sum_{l=1}^N \bfG_{n-1}^l \bfPsi_{n-1}^{K^i_n(n-1),l}\psi_{n-1}(\bfX_{n-1}^{K^i_n(n-1)})\psi'_{n-1}(\bfX_{n-1}^l)\\
&&\quad  \bfI_{n-1}^{K^i_n(n-1),l} \Big ) \Phi_n(\bfX^i_n,\bfX^i_n)|{\cal F}^N_{n-1},K_n^i(n-1)=k \Big ] \mathbb{P}\br{ K_n^i(n-1)=k|{\cal F}^N_{n-1} }\\
&=&\eta^N_{n-1}(G_{n-1})^2 \sum_{k,l=1}^N \calA^{k}_{n-1} \bfI_{n-1}^{k,l} \bfPsi_{n-1}^{k,l} \psi_{n-1}(\bfX_{n-1}^{k}) \psi'_{n-1}(\bfX_{n-1}^l) \\
&&\quad \frac{G_{n-1}(\bfX_{n-1}^l)}{N\eta^N_{n-1}(G_{n-1})} \mathbb{P}(K_n^i(n-1)=k|{\cal F}^N_{n-1}) M_n^{\otimes 2}(C \Phi_n)(\bfX^k_{n-1},\bfX^l_{n-1})\\
&=&\eta^N_{n-1}(G_{n-1})^2 \sum_{k,l=1}^N \calA^{k}_{n-1} \bfI_{n-1}^{k,l}  \bfPsi_{n-1}^{k,l} \psi_{n-1}(\bfX_{n-1}^{k})\psi'_{n-1}(\bfX_{n-1}^l) \\
&&\quad \frac{G_{n-1}(\bfX_{n-1}^k)}{N\eta^N_{n-1}(G_{n-1})} \frac{G_{n-1}(\bfX_{n-1}^l)}{N\eta^N_{n-1}(G_{n-1})}M_n^{\otimes 2}(C \Phi_n)(\bfX^k_{n-1},\bfX^l_{n-1})\\
&=&\mu_{\bfb_{n-1}}^N(\qpair_{{n-1,}n}(\Phi_n)).
\end{eqnarray*}

{\bf Case 4:} $\bfb(n)=\bfb(n-1)=1$.
We use the same argument as in Case~$3$, with the additional simplification:
$$
\bfI_{n-1}^{K^i_n(n-1),l}=\one_{K^i_n(n-1)=l} \mbox{ and } \bfPsi_{n-1}^{K^i_n(n-1),l}=1,
$$
which yields:
\[
\calA^i_n=\calA^{K^i_n(n-1)}_{n-1} (\frac{1}{N})^{-1}\eta^N_{n-1}(G_{n-1})^2  \sum_{l=1}^N \bfG_{n-1}^l \psi_{n-1}(\bfX^{l}_{n-1})\psi'_{n-1}(\bfX^l_{n-1}) \one_{K^i_n(n-1)=l}.
\]
This implies the particle at time $n-1$ with index $l$ is necessarily the ancestor of particle $i$ and we obtain:
\begin{eqnarray*}
\lefteqn{\mathbb{E}(\mu_{\bfb_n}^N(\Phi_n)|{\cal F}^N_{n-1})}\\
&=& \frac1N \mathbb{E}(\calA^i_n  \Phi_n(\bfX^i_n,\bfX^i_n)|{\cal F}^N_{n-1})\\
&=& \eta^N_{n-1}(G_{n-1})^2 \sum_{l=1}^N  \mathbb{E}\big [ \calA^{K^i_n(n-1)}_{n-1} \bfG_{n-1}^l \\
&&\quad \psi_{n-1}(\bfX_{n-1}^{K^i_n(n-1)})\psi'_{n-1}(\bfX_{n-1}^l)\one_{ K^i_n(n-1) = l} \Phi_n(\bfX^i_n,\bfX^i_n)|{\cal F}^N_{n-1} \big ]\\
&=& \eta^N_{n-1}(G_{n-1})^2 \sum_{l=1}^N  \mathbb{E}\big [ \calA^{K^i_n(n-1)}_{n-1} \bfG_{n-1}^l  \psi_{n-1}(\bfX_{n-1}^{K^i_n(n-1)})\psi'_{n-1}(\bfX_{n-1}^l) \\
&&\quad  \Phi_n(\bfX^i_n,\bfX^i_n)|{\cal F}^N_{n-1},{K^i_n(n-1)=l}  \big ] \mathbb{P}[{K^i_n(n-1)=l}|{\cal F}^N_{n-1}]\\
&=& \eta^N_{n-1}(G_{n-1})^2 \sum_{l=1}^N \calA^{l}_{n-1} \psi_{n-1}(\bfX_{n-1}^{l})\psi'_{n-1}(\bfX_{n-1}^l) \\
&&\quad \bfG_{n-1}^l \mathbb{P}[{K^i_n(n-1)=l}|{\cal F}^N_{n-1}] M_n^{\otimes 2}(C \Phi_n)(\bfX^l_{n-1},\bfX^l_{n-1})\
\\ 
&=&  \frac{1}{N^2}\sum_{k,l=1}^N \one_{k=l} \calA^{l}_{n-1} \psi_{n-1}(\bfX_{n-1}^{k})\psi'_{n-1}(\bfX_{n-1}^l)
\\
&&\quad {G_{n-1}(\bfX_{n-1}^k)}G_{n-1}(\bfX_{n-1}^l) M_n^{\otimes 2}(C \Phi_n)(\bfX^l_{n-1},\bfX^l_{n-1})\
\\ 
&=&\mu_{{\bfb_{n-1}}}^N(\qpair_{{n-1,}n}(\Phi_n)).
\end{eqnarray*}

\end{proof}

We now turn to the quadratic variation. We will repeatedly need the following lemma, which controls the number of descendants of a given individual.
\begin{Lem}[Number of descendants]\label{lem:descendants} In a multinomial SMC with bounded selection weights, it holds for any $m\geq 1$, $0 \leq p \leq n$ and $1\leq k \leq N$
\begin{align*}
& \bbE \br{ \sharp \set{\text{descendants at time $n$ of particle $k$ at time $p$}}^m  \times \prod_{q=p}^{n-1} \eta^N_q(G_q)^m \mid \calF^N_{p}} \\
& \qquad = \sum_{i_1, \ldots , i_m =1}^N \bbE \br{\one_{ K^{i_1}_n(p) = \ldots = K^{i_m}_n(p) = k} \prod_{q=p}^{n-1} \eta^N_q(G_q)^m  \mid \calF^N_{p}} \leq C,
\end{align*}
where in the above the constant $C$ is independent of $N$ ($C$ depends on $n-p$, the supremum norm of the weights, and $m$).
\end{Lem}
\begin{proof} We sum over all the possible ancestors at time $n-1$:
\[
\one_{ K^{i_1}_n(p) = \ldots = K^{i_m}_n(p) = k} = \sum_{i_1', \ldots , i_m' =1} \one_{ K^{i_1}_n(n-1) = i'_1, \ldots , K^{i_m}_n(n-1) = i'_m}  \one_{ K^{i_1'}_{n-1}(p) = \ldots = K^{i'_m}_{n-1}(p) = k},
\]
and remark that for multinomial distribution with bounded weights:
\[
\eta^N_{n-1}(G_{n-1})^m \bbP\br{ K^{i_1}_n(n-1) = i'_1, \ldots , K^{i_m}_n(n-1) = i'_m  \mid \calF^N_{n-1} } \leq \norm{G_{n-1}}_\infty^{m} \frac{1}{N^{\sharp\set{i_1, \ldots ,i_m}}} .
\]
In the sum over $i_1, \ldots ,i_m$ there are always $\bigo(N^l)$ terms with $\sharp \set{i_1, \ldots ,i_m} = l$ 
for all $l$: there are $N(N-1)\dots (N-l+1)$ choices for the $l$ different indices, multiplied by at most $l^{m}$ choices for the duplicates among them, so that in the end:
\begin{align*}
&\sum_{i_1, \ldots , i_m =1}^N \bbE \br{\one_{ K^{i_1}_n(p) = \ldots = K^{i_m}_n(p) = k} \prod_{q=p}^{n-1} \eta^N_q(G_q)^m  \mid \calF^N_{p}} \\
& \quad \leq C \sum_{i'_1, \ldots , i'_m =1}^N \bbE \br{\one_{ K^{i'_1}_{n-1}(p) = \ldots = K^{i'_m}_{n-1}(p) = k} \prod_{q=p}^{n-2} \eta^N_q(G_q)^m  \mid \calF^N_{p}} .
\end{align*}
We then iterate the estimate until we obtain the upper bound:
\[
C \sum_{i'_1, \ldots , i'_m =1}^N \one_{ i'_1 = \ldots = i'_m =k} = C .
\]
\end{proof}

\begin{proof}[Proof (Quadratic variation in Theorem~\ref{theorem:martingale})]
Let us now define 
$$
\begin{cases}
\calB^{i,j}_n & : = \calA^i_n \bfI^{i,j}_{n} \bfPsi^{i,j}_n \Phi_n(\bfX^i_n,\bfX^j_n) , \\
\overline \calB^{i,j}_n  & := \calB^{i,j}_n  - \mathbb{E}[\calB^{i,j}_n \mid \calF^N_{n-1}] ,
\end{cases}
$$
as well as
$$
V_n:=\mathbb{E}[(\mu_{\bfb_n}^N\pa{\Phi_n}-\mathbb{E}[ (\mu_{\bfb_n}^N\pa{\Phi_n}|{\cal F}^N_{n-1}])^2|{\cal F}^N_{n-1}]=   \mathbb{E}[(\frac{1}{N^2} \sum_{i,j=1}^N \overline  \calB^{i,j}_n)^2 \mid {\cal F}^N_{n-1}].
$$
We expand the square:
\begin{equation}\label{eq:expansion}
V_n=\frac{1}{N^4}\sum_{i=1}^N\sum_{j=1}^N\sum_{i'=1}^N\sum_{j'=1}^N \bbE [ \overline \calB^{i,j}_n \overline \calB^{i',j'}_n |{\cal F}^N_{n-1}].
\end{equation}

\emph{Step~$1$.} In the last expression, we notice that conditionally on ${\cal F}^N_{n-1}$, $\calB^{i,j}_n$ only involves random quantities associated with the re-sampling and mutations of particles $i$ and $j$. As a consequence, if $\set{i,j} \cap \set{i',j'} = \emptyset$, by independence in the multinomial re-sampling, $\overline \calB^{i,j}_n$ and $\overline \calB^{i',j'}_n $ are independent conditionally on ${\cal F}^N_{n-1}$ and the conditional expectation in~\eqref{eq:expansion} is zero.

As before, by conditional exchangeability in the multinomial re-sampling scheme, the quantity $\mathbb{E}[\calB^{i,j}_n \mid \calF^N_{n-1}]$ is independent of $i \neq j$ so that the following quantity is always a square:
\[
\mathbb{E}[\calB^{i,j}_n \mid \calF^N_{n-1}]\mathbb{E}[\calB^{i',j'}_n \mid \calF^N_{n-1}] \geq 0 ,
\]
and thus the conditional covariance satisfies $\bbE [ \overline \calB^{i,j}_n \overline \calB^{i',j'}_n |{\cal F}^N_{n-1}] \leq \bbE [ \calB^{i,j}_n \calB^{i',j'}_n |{\cal F}^N_{n-1}]$.
By upper bounding $\Phi_n$ and $\bfPsi_n$ by their supremum norm, we arrive at:
$$
V_n \leq \frac{C}{N^4}\sum_{i,j,i',j'=1}^N \one_{\set{i,j} \cap \set{i',j'} \neq \emptyset} \bbE [ |\calA^i_n| \bfI^{i,j}_n  |\calA^{i'}_n| \bfI^{i',j'}_n \mid {\cal F}^N_{n-1}].
$$

\emph{Step~$2$.} The particles with indices $i$ and $j$ on the one hand, and $i'$ and $j'$ on the other hand, have common ancestors at the latest coalescence $p_{\abs{\bfb_n}}$ per $\bfI^{i,j}_{n}$ and $\bfI^{i',j'}_{n}$ respectively. In the case where $\set{i,j} \cap \set{i',j'} \neq \emptyset$, these two groups share at least one particle so that these two ancestors at time $p_{\abs{\bfb_n}}$ are in fact necessarily the same. $\set{i,j} \cap \set{i',j'} \neq \emptyset$ thus implies almost surely:
\[
\bfI^{i,j}_n  \bfI^{i',j'}_n \leq \one_{K^i_n(p_{\abs{\bfb_n}})=K^{i'}_n(p_{\abs{\bfb_n}})=K^{j}_n(p_{\abs{\bfb_n}})=K^{j'}_n(p_{\abs{\bfb_n}})}.
\]
By definition, $\calA^i_n  = \calA^{K^{i}_n(p_{\abs{\bfb_n}}) }_{p_{\abs{\bfb_n}}} (1-1/N)^{-(n-p_{\abs{\bfb_n}})} \prod_{q=p_{\abs{\bfb_n}}}^{n-1} \eta_q^N(G_q)^2 $ so that the uniqueness of ancestors at time $p_{\abs{\bfb_n}}$ also implies that $\calA^i_n = \calA^{i'}_n$. 
We next  sum over the possible values $k$ of this unique ancestor to get (we also use that the weights $(G_q)_{q \geq 0}$ are bounded):
\[
{|}\calA^i_n{|} \bfI^{i,j}_n  {|}\calA^{i'}_n{|} \bfI^{i',j'}_n \leq {C} \sum_{k=1}^N \pa{ \calA^{k}_{p_{\abs{\bfb_n}}} }^2 \prod_{q=p_{\abs{\bfb_n}}}^{n-1} \eta_q^N(G_q)^4 \one_{K^i_n(p_{\abs{\bfb_n}})=K^{i'}_n(p_{\abs{\bfb_n}})=K^{j}_n(p_{\abs{\bfb_n}})=K^{j'}_n(p_{\abs{\bfb_n}})=k}  
\]

We can now sum over $i,i',j,j'$ and average conditionally on $\calF^N_{p_{\abs{\bfb_n}}}$, using Lemma~\ref{lem:descendants} to control the moments of the number of descendants of particle $k$ considered at the last coalescence time. This yields:
$$
\bbE[ V_n \mid \calF^N_{p_{\abs{\bfb_n}}} ] \leq \frac{C}{N^4}\sum_{k =1}^N \pa{ \calA^{k}_{p_{\abs{\bfb_n}}} }^2  .
$$

\emph{Step~$3$.} We now proceed iteratively on coalescences to show that for all coalescence $\alpha \geq 1$, it holds:

\begin{equation}\label{eq:step3}
\bbE[ V_n \mid \calF^N_{p_{\alpha}} ] \leq \frac{C}{N^4}\sum_{k_\alpha = 1}^N \pa{ \calA^{k_\alpha}_{p_{\alpha}} }^2  .
\end{equation}
We insist that the above estimate is false for '$\alpha = 0$', that is for $p_0 = 0 $ (the estimate is then $\bigo(N^2)$ due to the absence of a common ancestor) and this case will be treated in a final step below.

From the definition of $\calA^{k_\alpha}_{p_{\alpha}}$ we  have
$$
|\calA^{k_\alpha}_{p_{\alpha}}| \leq C |\calA^{K^{k_\alpha}_{p_{\alpha}}(p_{\alpha-1})}_{p_{\alpha-1}}| \prod_{q=p_{\alpha-1}}^{p_\alpha-1} \eta_q^N(G_q)^2  N \sum_{j_{\alpha}=1}^N \mathbf{G}_{p_{\alpha} -1}^{j_{\alpha}} \mathbf{I}_{p_\alpha,\alpha-1}^{{k_\alpha},j_{\alpha}}.
$$
Using that 
$$
\mathbf{G}_{p_{\alpha} -1}^{j_{\alpha}}\leq \frac{\max(G_{p_{\alpha}-1})}{N \eta^N_{p_{\alpha}-1}(G_{p_{\alpha}-1})}\leq \frac{C}{N\eta^N_{p_{\alpha}-1}(G_{p_{\alpha}-1})},
$$
and then taking the square and developing the sum with $j_\alpha,j'_\alpha$ indices, yields:
$$
|\calA^{k_\alpha}_{p_{\alpha}}|^2 \leq C |\calA^{K^{k_\alpha}_{p_{\alpha}}(p_{\alpha-1})}_{p_{\alpha-1}}|^2 \prod_{q=p_{\alpha-1}}^{p_\alpha-2} \eta_q^N(G_q)^4 \eta_{p_\alpha-1}^N(G_{p_\alpha-1})^2  \sum_{j_{\alpha},j'_\alpha=1}^N \mathbf{I}_{p_\alpha,\alpha-1}^{{k_\alpha},j_{\alpha}} \mathbf{I}_{p_\alpha,\alpha-1}^{{k_\alpha},j'_{\alpha}}.
$$
Summing with index over $k_{\alpha-1}$ the possible ancestors $K^{k_\alpha}_{p_{\alpha}}(p_{\alpha-1})$ of particle $k_\alpha$ at the previous coalescence, and remarking that by definition:
\[
\mathbf{I}_{p_\alpha,\alpha-1}^{k_\alpha,j_{\alpha}} \leq \one_{K^{k_\alpha}_{p_{\alpha}}(p_{\alpha-1}) = K^{j_\alpha}_{p_{\alpha}-1}(p_{\alpha-1})},
\]
we obtain,
\begin{align*}
& \sum_{k_\alpha = 1}^N |\calA^{k_\alpha}_{p_{\alpha}}|^2 \leq C \sum_{k_{\alpha-1}=1}^N |\calA^{k_{\alpha-1}}_{p_{\alpha-1}}|^2 \prod_{q=p_{\alpha-1}}^{p_\alpha-2} \eta_q^N(G_q)^4 \eta_{p_\alpha-1}^N(G_{p_\alpha-1})^2 \\
& \quad \times \sum_{k_\alpha ,j_{\alpha},j'_\alpha=1}^N  \one_{K^{k_\alpha}_{p_{\alpha}}(p_{\alpha-1}) = K^{j_\alpha}_{p_{\alpha}-1}(p_{\alpha-1})= K^{j'_\alpha}_{p_{\alpha}-1}(p_{\alpha-1})=k_{\alpha-1}}.
\end{align*}
and taking the average conditionally on $\calF^N_{p_{\alpha -1}}$ with a slight modification of Lemma~\ref{lem:descendants} (in which descendants are considered at different times, here particle $k_\alpha$ at time $p_\alpha$ and particles $j_\alpha,j_\alpha'$ at time $p_{\alpha}-1$, the details being left to the reader) yields~\eqref{eq:step3}.

\emph{Step~$4$.} We finally consider the quantity:
\[
 |\calA^{k_{1}}_{p_{1}}|^2 \leq C \prod_{q=0}^{p_1-1} \eta_q^N(G_q)^4  N^2 \sum_{j_{1},j'_1=1}^N \mathbf{G}_{p_{1}-1}^{j_{1}} \mathbf{G}_{p_{1}-1}^{j'_{1}} \mathbf{I}_{p_1,0}^{k,j_{1}}\mathbf{I}_{p_1,0}^{k,j'_{1}}.
\]
There is no coalescence encoded in the indicator functions, so we simply upper bound them by $1$ (this formally does not deteriorate the order in $N$), and since by definition $\sum_{j_{1}}^N \mathbf{G}_{p_{1}-1}^{j_{1}}  =1 $ we simply get:
\[
 |\calA^{k_{1}}_{p_{1}}|^2 \leq C N^2 .
\]
Summing over $k_1$ and dividing by $N^4$ we finally obtain
\[
\bbE[ V_n ] \leq \frac{C}{N} .
\]
{\emph{Step~$5$ (conclusion).} The above bound holds, with the same constants, at any time $p\leq n$ for the conditional variance of the increment between $p-1$ and $p$ of the martingale $p\mapsto \mu^N_{\bfb_p}\qpair_{p,n}(\Phi_n)$, since the test function $\qpair_{p,n}(\Phi_n)$ is bounded by $C\norm{\Phi_n}_\infty$. Summing over $p=1,\ldots,n$ (martingale increments are orthogonal) and adding the variance of the initial term $\mu^N_{\bfb_0}\qpair_{0,n}(\Phi_n)$, which is an empirical average over $N$ i.i.d. particles (or over pairs of distinct ones) and thus has variance $\bigo(1/N)$, yields the variance bound of the theorem. Finally, Steps~$2$--$4$ assume $\abs{\bfb_n}\geq 1$. For the $0$-coalescence plan, $\calA^i_n=(1-1/N)^{-(n+1)}\gamma^N_n(1)^2$ is bounded, and Step~$1$ directly yields $V_n\leq \frac{C}{N^4}\,\sharp\set{(i,j,i',j'): \set{i,j}\cap\set{i',j'}\neq\emptyset}\leq \frac{C}{N}$.}

\end{proof}

\section{Estimation of asymptotic variance landscapes}\label{sec:appli}


In all this section, we assume that for each time $p \geq 0$, the state $\bfX_p \in \calS_p$ contains all the information of its previous state in the sense that $\bfX_{p-1} = f_{p}(\bfX_p)$ for some deterministic measurable $f_{p}: \calS_p \to \calS_{p-1}$ . Typically $$\bfX_p = (X_{p-1},X_p) \in \calS^{2},$$ $(X_q)_{q \geq 0}$ being a Markov chain in $\calS$. For functions $\ph_p: \calS_p \to \bbR $, we denote $$\ph_{p-1}(\bfx_p) := \ph_{p-1}(f_{p}(\bfx_p)), $$ in particular, $\ph_{p-1}(\bfX_p) = \ph_{p-1}(\bfX_{p-1})$ for the considered chain.

\subsection{Main idea}

{Assume, again, given a SMC particle system performed with selection weights $(G_p)_{p \geq 0}$, and consider different selection weights $(\tilde G_p)_{p \geq 0}$, the Markov transitions being unchanged. We set for each $p \geq 0$:}
\[
\psi_p( \bfx_p) : = \psi'_p( \bfx_p) : =  \frac{\tilde G _ p}{G_p} ( \bfx_p) .
\]
By definition, for any coalescence plan $\bfb$, it holds
$
\mu^{(\psi \, G )}_{\bfb_n} = \mu^{(\tilde G )}_{\bfb_n}$.
{One can then estimate, \textit{a posteriori}, the asymptotic variance of the SMC estimator performed with the weights $(\tilde G_p)_{p \geq 0}$ as follows.}

\begin{Pro}[Asymptotic variance landscape estimation] Let a multinomial SMC particle system with data $(M _p,G_p)_{p \geq 0}$ be given. Under the conditions of Theorem~\ref{theorem:martingale}{, and assuming that the ratios $\tilde G_p/G_p$ are bounded}, the second-order estimators of the form
\begin{equation}\label{eq:pert_var_estim}
\sum_{p=0}^n \Big( \mu^{N,(G,\psi,\psi)}_{\mathbf{e}_{p,n}}\pa{\ph_n \otimes \ph_n} - \mu^{N,(G,\psi,\psi)}_{\mathbf{0}_n}\pa{\ph_n \otimes \ph_n} \Big)
\end{equation}
are unbiased estimators with variance $\bigo(1/N)$ of the multinomial SMC asymptotic variance $\tilde \sigma^2_n(\ph_n)$ associated with the weights $(\tilde G_p)_{p \geq 0}$.
\end{Pro}

\subsection{Generalization to SMC variance landscape estimation}
{The above idea can be generalized to estimate the asymptotic variance of \emph{any} multinomial SMC method, with initial condition $\tilde \eta_0$, Markov transitions $(\tilde M_p)_{p \geq 1}$ and selection weights $(\tilde G_p)_{p \geq 0}$, assuming that $\tilde\eta_0$ and $\tilde M_p(\bfx_{p-1},\, . \,)$ are absolutely continuous with respect to $\eta_0$ and $M_p(\bfx_{p-1},\, . \,)$. We denote by $\tilde\mu^{(\tilde G)}_{\bfb_n}$ the second-order averages associated with the data $(\tilde\eta_0,\tilde M_p,\tilde G_p)$.}
For a fixed coalescence plan $\bfb$, set $\rho_p := \frac{\dd \tilde M_p}{\dd M_p}$ ($\rho_0 := \frac{\dd\tilde\eta_0}{\dd\eta_0}$) and
		\[
		\psi_p := \rho_p\,\frac{\tilde G_p}{G_p}, \qquad \psi'_p := \rho_p^{\,1-\bfb(p)}\,\frac{\tilde G_p}{G_p}, \qquad 0\le p\le n-1,
		\]
		that is, the density is dropped in $\psi'_p$ at coalescence times, where the move of $\bfX'$ is discarded. Then $\mu^{(\psi G,\psi' G)}_{\bfb_n}(\Phi_n)=\tilde\mu^{(\tilde G)}_{\bfb_n}(\tilde\Phi_n)$ with the modified test function $\tilde\Phi_n(\bfx,\bfx') := \Phi_n(\bfx,\bfx')\,\rho_n(\bfx)\,\rho_n(\bfx')^{1-\bfb(n)}$ accounting for the last transition. Since Theorem~\ref{theorem:martingale} holds for any bounded auxiliary functions and a fixed plan, the estimators $\mu^{N,(G,\psi,\psi')}_{\bfb_n}$ remain unbiased with $\bigo(1/N)$ variance, provided the densities $\rho_p$ and the ratios $\tilde G_p / G_p$ are bounded. {Replacing in~\eqref{eq:pert_var_estim}, for each plan $\bfb\in\set{\mathbf{e}_{p,n},\mathbf{0}_n}$, the auxiliary functions $(\psi,\psi)$ by the above plan-dependent $(\psi,\psi')$ and the test function $\ph_n\otimes\ph_n$ by the corresponding $\tilde\Phi_n$, we then obtain an unbiased estimator with variance $\bigo(1/N)$ of the asymptotic variance of any multinomial SMC algorithm.}

 
\subsection{Application to an Importance-SMC sampling method }
We now turn to the proof of the Propositions 3.6 and 3.9 of the companion paper~\cite{companionPractice}.

In~\cite{companionPractice}, an Importance - SMC is studied which can be recast within the present formalism in the following way:

\begin{itemize}

\item The positive weights $ (G^\theta_p)_{p \geq 0}$ are smoothly indexed by parameters $\theta\in \Theta$, where $\Theta$ is some parameter vector space, and written in the form
\begin{align}
  G^\theta_{p}({\bf x}_{p})& : = \frac{g^\theta_{p}(\bfx_p)}{ g^\theta_{p-1}\pa{f_{p}(\bfx_p)}} = \frac{g^\theta_{p}(x_0, \ldots , x_p)}{ g^\theta_{p-1}\pa{x_0, \ldots , x_{p-1}}} = \frac{g^\theta_{p}}{ g^\theta_{p-1}}(\bfx_{p})  , \label{eq:weight_pot}
\end{align}
 with the convention $ g^\theta_{-1}=1$. $g^\theta_p$ are called \emph{importance functions}. In particular, note that by definition of the considered notation:
 \[
 g_{p-1}(\bfX_p) = g_{p-1}(\bfX_{p-1}) .
 \]

\item The horizon time $n$ is fixed, and the associated final function in the classical SMC estimator is of the form:
$$\ph^\theta_n := \frac{\phi}{g^\theta_{n-1}} ,$$ for some given function $\phi:\calS_{n} \to \bbR$ of physical interest.
\end{itemize}
A telescopic simplification then enables to rewrite the first-order Feynman-Kac  average  as  
\begin{align}\label{eq:E_FK}
  \gamma_n\pa{\ph^\theta_n} =\gamma_n\pa{\frac{\phi}{g^\theta_{n-1}}} =
  \bbE \br{ \frac{\phi}{g^\theta_{n-1}}(\bfX_n)g^\theta_{n-1}(\bfX_{n}) }   
  =\bbE[\phi(\bfX_n)],  
\end{align}
which is independent of the importance functions and weights.
This identity can be exploited to perform a hybrid Importance - SMC sampling which estimates~\eqref{eq:E_FK} with the classical non-normalized empirical distribution $\gamma^N_n\pa{{\phi}/{g^\theta_{n-1}}}$, a strategy appearing relevant for rare event estimation (see the companion paper~\cite{companionPractice}).

\subsection{Second-order averages and asymptotic variance}

Second-order Feynman-Kac averages as defined in Section~\ref{sec:secondFK} are implicitly used in the companion paper~\cite{companionPractice} with the notation presented in this section. Because the work is focused on the asymptotic variance of SMC estimation, only coalescence plans with $0$ or $1$ coalescence are considered. 

For the $0$-coalescence case, one denotes $$\mu_n : = \mu_{\mathbf{0}_n}\pa{ \frac{\phi}{g^\theta_{n-1}} \otimes \frac{\phi}{g^\theta_{n-1}} } = \bbE\pa{ \phi( \bfX_n ) }^2, $$ which is fully independent of $\theta$. For the $1$-coalescence case (with coalescence at time $p \leq n$), one denotes  
$$\mu_{p,n}(\theta) := \mu^{(G^\theta)}_{\mathbf{e}_{p,n}}\pa{\frac{\phi}{g^\theta_{n-1}} \otimes \frac{\phi}{g^\theta_{n-1}}}.
$$
The following formula is used as a definition in ~\cite[Definition 2.6]{companionPractice}.
\begin{Lem} It holds for all $0\leq p \leq n$,
$$
\mu_{p,n}(\theta)  = \bbE\br{ \frac{\bbE\br{\phi(\bfX_n) \mid \bfX_p}^2}{g_{p-1}^\theta(\bfX_{p-1})} } \bbE\br{ g_{p-1}^\theta(\bfX_{p-1})}.
$$ 
\end{Lem}
\begin{proof} This is a direct consequence of telescopic simplification of the importance functions in the definition of the second-order average. Indeed,  
    \[
    \bbE\br{\frac{\phi}{g^\theta_{n-1}}(\bfX_n) \frac{g^\theta_{n-1}}{g^\theta_{n-2}}(\bfX_{n-1}) \ldots \frac{g^\theta_{p}}{g^\theta_{p-1}}(\bfX_{p}) \mid \bfX_p} = \frac{\bbE\br{\phi(\bfX_n) \mid \bfX_p}}{g_{p-1}^\theta(\bfX_{p-1})}
    \]
as well as 
\[
\frac{g^\theta_{p-1}}{g^\theta_{p-2}}(\bfX_{p-1}) \ldots \frac{g^\theta_{0}}{g^\theta_{-1}}(\bfX_{0}) =  g^\theta_{p-1}(\bfX_{p-1}) ,
\]
and the result follows from the definition of second-order average with a single coalescence at $p$.
\end{proof}

\textbf{Main idea.} One can then write the SMC asymptotic variance of the main estimator $\gamma^N_{n}(\phi/g^{\theta}_{n-1})$ with second order averages in Lemma~\ref{lem:asymptoticvariancedecomposition} as:
\begin{equation}\label{eq:as_var_theta}
\sigma^2_n(\theta) := \sum_{p=0}^n \Big( \mu^{(G^\theta)}_{\mathbf{e}_{p,n}}\pa{\frac{\phi}{g^\theta_{n-1}} \otimes \frac{\phi}{g^\theta_{n-1}}} - \mu_n \Big) 
\end{equation}
in which the dependence in $\theta$ indicates that this asymptotic variance corresponds to a SMC performed with the selection weights $(G^\theta_p)_{p \geq 0}$. The key idea is now to re-write the second-order measures in the right-hand side of~\eqref{eq:as_var_theta} using selection weights $G^{\theta_0}_{p\geq 0}$ with a possibly different parameter $\theta_0 \neq \theta$. Then, using a single SMC particle system generated with $G^{\theta_0}_{p\geq 0}$ selection weights, one will construct estimators as studied in Section~\ref{sec:estim_main} to estimate $\sigma^2_n(\theta)$ for all possible $\theta$ (the asymptotic variance 'landscape').
 
To do so, we denote for each $0 \leq p \leq n$ and each $0 \leq q \leq n-1$ the auxiliary functions:
\begin{align}\label{eq:psireweight} \psi_q^{p,\theta\mid \theta_0}=\begin{cases}
       & 1  \quad \text{if} \quad  q \neq p - 1 , \\
       & \frac{g_{p-1}^{\theta_0}}{g_{p-1}^{\theta}} \quad \text{if} \quad q = p - 1 ,
    \end{cases}
\end{align}
as well as 
\begin{align}\label{eq:psireweightprime} {\psi_q'}^{p,\theta\mid \theta_0}=\begin{cases}
       & 1  \quad \text{if} \quad  q \neq p - 1 , \\
       & \frac{g_{p-1}^{\theta}}{g_{p-1}^{\theta_0}} \quad \text{if} \quad q = p - 1 ,
    \end{cases}
\end{align}
and remark the following.
\begin{Lem}\label{lem:reweighting} 
For any $1$-coalescence plan and any $\theta,\theta_0\in \Theta$, it holds:
$$ 
\mu^{(G^\theta)}_{\mathbf{e}_{p,n}}(\frac{\phi}{g^\theta_{n-1}} \otimes \frac{\phi}{g^\theta_{n-1}}   ) = \mu_{\mathbf{e}_{p,n}}^{(\psi^{p,\theta\mid \theta_0}\, G^{\theta_0}, {\psi'}^{p,\theta\mid \theta_0} \, G^{\theta_0} )}(\frac{\phi}{g^{\theta_0}_{n-1}} \otimes \frac{\phi}{g^{\theta_0}_{n-1}} ).
$$ 
\end{Lem}
\begin{proof}
We begin by writing trivially for any coalescence plan $\bfb$ that
\begin{align} \label{eq:prod_tel}
\nonumber &\mu_{\bfb_n}^{(G^{\theta})}= \bbE_{\bfb_n}[\frac{\phi(\bfX_n)\phi(\bfX_n')}{g^{\theta}_{n-1}(\bfX_n)g^{\theta}_{n-1}(\bfX'_{n})}\prod_{q=0}^{n-1}\frac{ G^{\theta}_{q}(\bfX_{q}) G^{\theta}_{q}(\bfX'_{q})}{G^{\theta_0}_{q}(\bfX_{q}) G^{\theta_0}_{q}(\bfX'_{q})}\prod_{q=0}^{n-1} G^{\theta_0}_{q}(\bfX_{q}) G^{\theta_0}_{q}(\bfX'_{q})] , \\ 
 &= \bbE_{\bfb_n}[\frac{\phi(\bfX_n)\phi(\bfX_n')}{g^{\theta}_{n-1}(\bfX_n)g^{\theta}_{n-1}(\bfX'_{n})}\prod_{q=0}^{n-1}  \frac{ g^{\theta}_{q}(\bfX_{q}) g^{\theta}_{q}(\bfX'_{q})}{ g^{\theta}_{q-1}(\bfX_{q}) g^{\theta}_{q-1}(\bfX'_{q})} \frac{ g^{\theta_0}_{q-1}(\bfX_{q})g^{\theta_0}_{q-1}(\bfX_{q}')}{ g^{\theta_0}_{q}(\bfX_{q}) g^{\theta_0}_{q}(\bfX'_{q})} \prod_{q=0}^{n-1} G^{\theta_0}_{q}(\bfX_{q}) G^{\theta_0}_{q}(\bfX'_{q}) ].
\end{align}
By definition of $\bfX'$, $g^{\theta}_{p-1}(\bfX_{p}') = g^{\theta}_{p-1}(\bfX_{p}) = g^{\theta}_{p-1}(\bfX_{p-1}) $ if $p$ is a coalescence time of the plan, while else $g^{\theta}_{q-1}(\bfX_{q}') = g^{\theta}_{q-1}(\bfX_{q-1}') $. In the same way, $g^{\theta}_{q-1}(\bfX_{q}) = g^{\theta}_{q-1}(\bfX_{q-1}) $ for any $q \geq 0$. Hence for the 1-coalescence plan $\mathbf{e}_{p,n}$ with coalescence at time $p < n$, the first product in~\eqref{eq:prod_tel} is telescopic except for the term:
\[
\frac{g^{\theta_0}_{p-1}(\bfX'_{p})}{g^{\theta}_{p-1}(\bfX'_{p})} = \frac{g^{\theta_0}_{p-1}(\bfX_{p-1})}{g^{\theta}_{p-1}(\bfX_{p-1})}  
\]
which yields by telescopic simplification (note that $g_{n-1}(\bfX_{n}') = g_{n-1}(\bfX_{n-1}')$ if $ p < n$):
\begin{align*}
\mu_{\mathbf{e}_{p,n}}^{(G^{\theta})}&=\bbE_{\mathbf{e}_{p,n}}[\frac{\phi(\bfX_n)\phi(\bfX_n')}{g^{\theta_0}_{n-1}(\bfX_n)g^{\theta_0}_{n-1}(\bfX'_{n})} \frac{g_{p-1}^{\theta_0}(\bfX_{p-1})}{g_{p-1}^{\theta}(\bfX_{p-1})}\frac{g_{p-1}^{\theta}(\bfX'_{p-1})}{g_{p-1}^{\theta_0}(\bfX'_{p-1})}\prod_{q=0}^{n-1} G^{\theta_0}_{q}(\bfX_{q}) G^{\theta_0}_{q}(\bfX'_{q})]\\
&=\bbE_{\mathbf{e}_{p,n}}[\frac{\phi(\bfX_n)\phi(\bfX_n')}{g^{\theta_0}_{n-1}(\bfX_n) g^{\theta_0}_{n-1}(\bfX'_{n})} \prod_{q=0}^{n-1} G^{\theta_0}_{q}(\bfX_{q})\psi^{p,\theta\mid \theta_0}_q(\bfX_q) G^{\theta_0}_{q}(\bfX'_{q}){\psi'}^{p,\theta\mid \theta_0}_q(\bfX'_q)]
.
\end{align*}
In the case $p=n$, the product in~\eqref{eq:prod_tel} is fully telescopic, but $g^{\theta_0}_{n-1}(\bfX_{n}') = g^{\theta_0}_{n-1}(\bfX_{n-1})$, and the resulting factor is :
\begin{align*}
& \frac{1}{g^{\theta}_{n-1}(\bfX_{n-1})g^{\theta}_{n-1}(\bfX_{n-1})}   \frac{ g^{\theta}_{n-1}(\bfX_{n-1}) g^{\theta}_{n-1}(\bfX'_{n-1})}{ g^{\theta_0}_{n-1}(\bfX_{n-1}) g^{\theta_0}_{n-1}(\bfX'_{n-1})}  \\
& \qquad =  \frac{1}{g^{\theta_0}_{n-1}(\bfX_{n-1})g^{\theta_0}_{n-1}(\bfX_{n-1})}  \frac{g_{n-1}^{\theta_0}(\bfX_{n-1})}{g_{n-1}^{\theta}(\bfX_{n-1})}\frac{g_{n-1}^{\theta}(\bfX'_{n-1})}{g_{n-1}^{\theta_0}(\bfX'_{n-1})} \\
& \qquad =  \frac{1}{g^{\theta_0}_{n-1}(\bfX_{n})g^{\theta_0}_{n-1}(\bfX'_{n})} \psi^{n,\theta\mid \theta_0}_{n-1}(\bfX_{n-1}) {\psi'}^{n,\theta\mid \theta_0}_{n-1}(\bfX_{n-1}')  
\end{align*}
\end{proof}
It is thus now possible to estimate the second-order averages considered above, for any $\theta \in \Theta$, by using estimators built on a SMC performed with  $G^{\theta_0}$ weights.

\subsection{Estimation of the asymptotic variance landscape}

Let us now fix $\theta_0 \in \Theta$, and consider a SMC particle system generated using the weight functions $(G^{\theta_0}_q)_{q \geq 0}$. We denote by  $\mu_{\mathbf{0}_n}^{N,(G^{\theta_0},1,1)}$ the second-order estimator~\eqref{eq:def_estim_1} associated with the $0$-coalescence plan and the auxiliary functions $\psi_q=\psi'_q=1$ for all $q\geq 0$. In the companion paper~\cite{companionPractice}, this measure valued estimator is evaluated on the target observable function and is denoted:
\[
\mu_n^{N,\theta_0} := \mu_{\mathbf{0}_n}^{N,(G^{\theta_0},1,1)}\pa{\frac{\phi}{g^{\theta_0}_{n-1}} \otimes \frac{\phi}{g^{\theta_0}_{n-1}}}.
\]
In the same way, let us denote by
$\mu_{\mathbf{e}_{p,n}}^{N,(G^{\theta_0},\psi^{p,\theta\mid \theta_0}, {\psi'}^{p,\theta\mid \theta_0})}$ the associated second-order estimator~\eqref{eq:def_estim_1} with $1$-coalescence plan at time $p$ and auxiliary functions $(\psi_q^{p,\theta\mid \theta_0}, {\psi'}_q^{p,\theta\mid \theta_0})$ for $q \geq 0$ as defined by~\eqref{eq:psireweight}-\eqref{eq:psireweightprime}. Again, in the companion paper~\cite{companionPractice}, the latter is evaluated on the target observable function and is denoted
\[
\mu_{p,n}^{N,\theta_0} := \mu_{\mathbf{e}_{p,n}}^{N,(G^{\theta_0},\psi^{p,\theta\mid \theta_0}, {\psi'}^{p,\theta\mid \theta_0})} \pa{\frac{\phi}{g^{\theta_0}_{n-1}} \otimes \frac{\phi}{g^{\theta_0}_{n-1}}} .
\]

As a direct consequence of Lemma~\ref{lem:reweighting} and  Corollary~\ref{corollary:martingale}, we obtain the following.
\begin{Pro} Assume that for each $\theta \in \Theta$ and $q \geq 0$, the log importance functions  $\log g^\theta_q $  are uniformly bounded,
and that $\phi$ is bounded. Then for all $\theta,\theta_0 \in \Theta$ and $0 \leq p \leq n$, the estimators $\mu_{p,n}^{N,\theta_0}(\theta)$ (resp. $\mu_{n}^{N,\theta_0}$) are unbiased estimators of $\mu_{p,n}(\theta)$ (resp. $\mu_{n}$), with variance bounded by $C/N$, where $C$ only depends on $n$ and on the uniform bounds on target and importance functions.
\end{Pro}

 From this result, we  deduce Proposition 3.6 of the companion paper~\cite{companionPractice}: one can estimate without bias and with variance $\bigo(1/N)$ the asymptotic variance \eqref{eq:as_var_theta} of any virtual importance SMC method performed with parameter $\theta$ instead of $\theta_0$.
    

\subsection{Estimation of asymptotic variance derivatives}
Let us now assume that $\Theta \subset \mathbb R^d$ is an open domain. Let $k=(k_1,\ldots, k_d)$, and $j=(j_1,\ldots, j_d)$ $\in \bbN^d$ be  multi-indexes and let us denote $\binom{k}{j}=\binom{k_1}{j_1}\binom{k_2}{j_2}\cdots\binom{k_d}{j_d}$, as well as $\partial^{(k)}_\theta := \partial^{k_1}_{\theta_1} \ldots \partial^{k_d}_{\theta_d}$. We recall that if $f,f':\Theta \to \bbR$ are two smooth functions, the multi-index Leibniz (product) rule reads:
\[
\partial^{(k)} (f f') = \sum_{0 \leq j \leq k} \binom{k}{j} \partial^{(k-j)}f \, \partial^{(j)}f'. 
\]
\begin{Lem}\label{lem:derivatives}
Assume $\phi$ and all partial derivatives in $\theta$ of $\log g^\theta_q $ of order at most $k$ are uniformly bounded. For any $\theta,\theta_0\in \Theta$, and for any $1$-coalescence plan  $\mathbf{e}_{p,n},$  $p\in \llbracket 0,n \rrbracket$, it holds

 $$
 \partial^{(k)}_\theta \mu_{p,n}(\theta) := \partial^{(k)}_\theta \br{ \mu^{(G^\theta)}_{\mathbf{e}_{p,n}}(\frac{\phi}{g^\theta_{n-1}} \otimes \frac{\phi}{g^\theta_{n-1}}) } =
 \sum_{0 \leq j \leq k} \binom{k}{j}
 \mu_{\mathbf{e}_{p,n}}^{(\psi^{j,p,\theta\mid \theta_0}\, G^{\theta_0}, {\psi'}^{k-j,p,\theta\mid \theta_0} \, G^{\theta_0} )} \pa{ \frac{\phi}{g^{\theta_0}_{n-1}} \otimes \frac{\phi}{g^{\theta_0}_{n-1}} }.
$$ 
in which
\begin{align}\label{eq:psiderivative}
\psi_q^{j,p,\theta \mid \theta_0}& =
\begin{cases}
    1 \quad \text{if} \quad q \neq p-1 , \\
    \partial^{(j)}_\theta\frac{g_{p-1}^{\theta_0}}{g_{p-1}^{\theta}} \quad \text{if} \quad q = p-1 ,
\end{cases}  
\\
{\psi'}_q^{k-j,p,\theta \mid \theta_0}& =
\begin{cases}
    1 \quad \text{if} \quad q \neq p-1 , \\
    \partial^{(k-j)}_\theta\frac{g_{p-1}^{\theta}}{g_{p-1}^{\theta_0}} \quad \text{if} \quad q = p-1 .
\end{cases} 
\end{align}


\end{Lem}
\proof{

It follows from Lemma~\ref{lem:reweighting} that
\begin{align*}
&\partial^{(k)}_\theta \mu_{\mathbf{e}_{p,n}}^{(G^{\theta})} \pa{ \frac{\phi}{g^{\theta}_{n-1}} \otimes \frac{\phi}{g^{\theta}_{n-1} } } \\
 &=\bbE_{\mathbf{e}_{p,n}}[\frac{\phi(\bfX_n)\phi(\bfX_n')}{g^{\theta_0}_{n-1}(\bfX_n)g^{\theta_0}_{n-1}(\bfX'_{n})} \partial^{(k)}_\theta \left( \frac{g_{p-1}^{\theta_0}}{g_{p-1}^{\theta}}(\bfX_{p-1})\frac{g_{p-1}^{\theta}}{g_{p-1}^{\theta_0}}(\bfX'_{p-1})\right) \prod_{q=0}^{n-1} G^{\theta_0}_{q}(\bfX_{q}) G^{\theta_0}_{q}(\bfX'_{q})],\\
&=\bbE_{\mathbf{e}_{p,n}}[\frac{\phi(\bfX_n)\phi(\bfX_n')}{g^{\theta_0}_{n-1}(\bfX_n)g^{\theta_0}_{n-1}(\bfX'_{n})}  \left( \sum_{j\leq k} \binom{k}{j} \partial^{(j)}_\theta \frac{g_{p-1}^{\theta_0}}{g_{p-1}^{\theta}}(\bfX_{p-1})\partial^{(k-j)}_\theta\frac{g_{p-1}^{\theta}}{g_{p-1}^{\theta_0}}(\bfX'_{p-1})\right) \prod_{q=0}^{n-1} G^{\theta_0}_{q}(\bfX_{q}) G^{\theta_0}_{q}(\bfX'_{q})],
\end{align*}
where we have used dominated convergence assumptions in order to differentiate under the expectation. $\square$ 
}

As before, let us denote by
$\mu_{\mathbf{e}_{p,n}}^{N,(G^{\theta_0},\psi^{j,p,\theta\mid \theta_0}, {\psi'}^{k-j,p,\theta\mid \theta_0})}$ the second-order estimator~\eqref{eq:def_estim_1} with $1$-coalescence plan at time $p$ and auxiliary functions $(\psi_q^{j,p,\theta\mid \theta_0}, {\psi'}_q^{k-j,p,\theta\mid \theta_0})$ for $q \geq 0$ as defined above. It is straightforward to check that by construction:
\[
\partial_\theta^{(k)} \mu_{p,n}^{N,\theta_0}(\theta) = \sum_{0\leq j \leq k} \binom{k}{j} \mu_{\mathbf{e}_{p,n}}^{N,(G^{\theta_0},\psi^{j,p,\theta\mid \theta_0}, {\psi'}^{k-j,p,\theta\mid \theta_0})}\pa{\frac{\phi}{g^{\theta_0}_{n-1}} \otimes \frac{\phi}{g^{\theta_0}_{n-1}}} ,
\]
in which the left hand side is precisely the notation used in the companion paper~\cite{companionPractice} to estimate the $k$-th order derivative. 

It follows from Lemma~\ref{lem:derivatives} and Corollary~\ref{corollary:martingale} that an unbiased estimator of $\partial_\theta^{(k)} \mu_{p,n}(\theta) $ is $\partial_\theta^{(k)} \mu_{p,n}^{N,\theta_0}(\theta) $. 

\begin{Pro} Assume $\phi$ and all partial derivatives in $\theta$ of $\log g^\theta_q $ of order at most $k$ are uniformly bounded. For any $\theta,\theta_0\in \Theta$, and for any $1$-coalescence plan  $\mathbf{e}_{p,n},$  $p\in \llbracket 0,n \rrbracket$, $\partial_\theta^{(k)} \mu_{p,n}^{N,\theta_0}(\theta) $ is an unbiased estimator of $\partial_\theta^{(k)} \mu_{p,n}(\theta) $ with variance bounded by $C/N$, $C$ depending only on $n$ and the uniform bound on the target and importance function partial derivatives.
\end{Pro}

From this result, we  deduce Proposition 3.9 of the companion paper~\cite{companionPractice}: one can estimate without bias and with variance $\bigo(1/N)$ the  derivative of order $k$ of the asymptotic variance \eqref{eq:as_var_theta} of any virtual importance SMC method performed with parameter $\theta$ instead of $\theta_0$.

\bibliographystyle{plain}
\bibliography{mathias,variance,optim}

\end{document}